\documentclass[reqno,11pt]{amsart}
\usepackage{amssymb, amsmath}
\usepackage{graphicx}

\usepackage{graphics}

\usepackage{hyperref}

\usepackage[makeroom]{cancel}
\usepackage{soul}

\usepackage{color}
\definecolor{darkgreen}{rgb}{0,0.55,0}

\newcommand{\CP}{\mathbb{CP}}

\newcommand{\RP}{\mathbb{RP}}

\newcommand{\R}{\mathbb{R}}

\newcommand{\tU}{{U}_+}
\newcommand{\ttU}{{U}_-}
\newcommand{\Z}{\mathbb{Z}}

\newcommand{\Tr}{\mbox{Tr}}

\renewcommand{\d}{\mathrm{d}}

\def\be{\begin{equation}}
\def\ee{\end{equation}}

\def\p{\partial}

\newcommand{\hook}{{\setlength{\unitlength}{11pt}   
                   \begin{picture}(.833,.8)
                   \put(.15,.08){\line(1,0){.35}}
                   \put(.5,.08){\line(0,1){.5}}
                   \end{picture}}}

\usepackage{bm}
\usepackage{enumerate}

\newtheorem{theo}{Theorem}[section] 
\newtheorem{prop}[theo]{Proposition}  

\newtheorem{defi}[theo]{Definition}

\theoremstyle{definition}
\newtheorem{example}[theo]{Example}

\def\E{\mathcal{E}}
\def\X{\mathcal{X}}
\def\Y{\mathcal{Y}}

\newcounter{mnotecount}[section]

\renewcommand{\themnotecount}{\thesection.\arabic{mnotecount}}

\newcommand{\mnote}[1]
{\protect{\stepcounter{mnotecount}}$^{\mbox{\footnotesize
$
\bullet$\themnotecount}}$ \marginpar{
\raggedright\tiny\em
$\!\!\!\!\!\!\,\bullet$\themnotecount: #1} }

\numberwithin{equation}{section}

\begin{document}
\date{December 21, 2026}
\title{Einstein--Maxwell instantons from projective plane} 
\author[Bernardo Araneda]{Bernardo Araneda}
\address[Bernardo Araneda]{School of Mathematics and Maxwell Institute for Mathematical Sciences, University of Edinburgh, EH9 3FD, UK}
\email{baraneda@ed.ac.uk}

\author{Maciej Dunajski}
\address[Maciej Dunajski]{Department of Applied Mathematics and Theoretical Physics\\ 
University of Cambridge\\ Wilberforce Road, Cambridge CB3 0WA\\ UK\\ and Faculty of Physics, University of Warsaw\\ Pasteura 5, 02-093 Warsaw\\ Poland.}
\email{m.dunajski@damtp.cam.ac.uk}

\maketitle
\begin{abstract}
We develop a formalism for the construction of Einstein-Maxwell gravitational instantons, combining K\"ahler geometry with hidden symmetries of the Riemannian Einstein-Maxwell system. These symmetries are encoded in the Ehlers group and closely connected to projective geometry. For scalar-flat K\"ahler and conformally K\"ahler geometries, we prove that the Ehlers group preserves different forms of the K\"ahler condition, establishing explicit maps between different sectors of K\"ahler and Einstein-Maxwell geometry. As an application, we uncover the origin of the new asymptotically flat Einstein-Maxwell instanton constructed in \cite{AD25}, showing in particular that it has a multi-centre structure.
\end{abstract}

\section{Introduction}
\label{sec:intro}

The harmonic map formulation \cite{Bunting,Mazur} of the Einstein--Maxwell equations led to a generalisation of the black-hole uniqueness theorems. The Kerr--Newman family of solutions parametrised by the mass, angular momentum and electric charges  exhausts stationary and analytic Einstein--Maxwell black holes with connected horizon \cite{Chrusciel}. The analytic continuation of the Kerr--Newman solutions to Riemannian signature gives asymptotically flat (AF) Einstein--Maxwell gravitational instantons \cite{GibbonsHawking}. The other known family of AF Einstein--Maxwell instantons arises by analytic continuation
of the Israel--Wilson-Perjes (IWP) solutions. It was an outstanding problem to decide whether the Lorentzian Einstein--Maxwell uniqueness theorem extends to the Riemannian signature, or whether there are gravitational instantons which belong to neither Kerr--Newman nor the IWP classes. The problem of uniqueness of Kerr--Newman was specifically listed by Yau in his collection of open problems \cite{Yau}. In \cite{AD25} we provided a negative answer to Yau's question and 
proved that the Riemannian Einstein--Maxwell uniqueness conjecture does not hold.
\begin{theo}[Araneda--Dunajski (2025) \cite{AD25} ]
\label{theo0}
There exists a three--parameter family of AF Hermitian toric Einstein--Maxwell 
instantons on $M=\CP^2\setminus{S^1}$ with the rod structure consisting of four rods and three nodes.
\end{theo}
Above and in what follows, we use the terminology of the rod structure formalism for gravitational instantons \cite{CT0}, for details cf. \S\ref{sec:rodstructures}.
The rod structure of the Kerr--Newman family consists of three rods and two nodes, and the non--Ricci-flat IWP metrics are,
with the exception of the extremal Reissner–Nordstr\"om metric, non-Hermitian. Therefore, the metrics underlying Theorem \ref{theo0} go beyond the previously known classes of instantons.
In \cite{AD25} these metrics have been given explicitly and their regularity has been established,  but we gave no indication of how we arrived at these solutions. The aim of this paper is to fill this gap and present a solution generation technique based on integrability. The method relies on the existence of one Killing vector $K$  and (unlike the Lorentzian 
Ehlers--Geroch--Kinnersley  setup) brings up classical projective geometry. This will be presented in \S\ref{sec:RiemannianEM} where we shall prove
\begin{theo}
\label{theo1}
The $U(1)$--invariant Riemannian Einstein--Maxwell equations are equivalent to the harmonic map
equations arising as critical points of the functional
\be
E[h, \Psi]=\int_B (s_h+2|d\Psi|^2)\mbox{vol}_B
\ee
where $|d\Psi|^2$ is defined in \eqref{dPsi}, $h=|K|^2g-K^{\flat}\otimes K^{\flat}$ is the Riemannian metric on the three-dimensional space of orbits $B$ of the $U(1)$ isometry in $M$ with the Ricci scalar $s_h$, and $\Psi:B\rightarrow X$ where $X=SL(3, \R)/GL(2, \R)$ is
a four--dimensional manifold with  a $(2, 2)$--signature Einstein metric $G$ with anti--self--dual Weyl tensor
and isometric $SL(3, \R)$ action.
\end{theo}

With the exception of the IWP metrics, and of very recent developments \cite{Teo, Jones2026, DMT, ADN1, ADN2}, all explicitly known $U(1)$ invariant Einstein--Maxwell or Ricci--flat instantons are either K\"ahler or are conformal to K\"ahler. We shall use the $SU(\infty)$--Toda formulation \cite{Araneda:2023xnv, todaligned} to show that the $SL(3, \R)$ action resulting from Theorem \ref{theo1} preserves this condition.
\begin{theo}
\label{theo2}
Let $(M, g, F)$ be a $U(1)$ invariant Einstein--Maxwell manifold such that the self--dual part of the Maxwell field $F^+$ is the K\"ahler 
form of a metric conformally related to $g$, and the Ricci tensor of $g$ is Hermitian. Then the $SL(3, \R)$ action pulled back from $X$ to $B$ acts
on the solution space of Einstein--Maxwell equations and  preserves the conformal to K\"ahler condition.
\end{theo} 
The combination of Theorems \ref{theo1} and \ref{theo2} leads to an explicit construction
of instantons of Theorem \ref{theo0} which can be broken into four steps
\begin{itemize}
\item Reinterpret the five--dimensional family of ALF conically singular  Chen--Teo Ricci--flat metrics \cite{CT2} as
solutions to Riemannian Einstein--Maxwell equations with the self--dual Maxwell field $F^+$ given by the Hermitian form, and anti--self--dual Maxwell field $F^-$ equal to zero.
\item Consider a one--parameter family of elements of $SL(3, \R)$ parametrised by the {\em electric charge} $Q\in \R$ with orbits in the  Einstein--Maxwell solution space having $F^-\neq 0$ if $Q\neq 0$.
\item Restrict the six--dimensional parameter space of the resulting Hermitian toric ALF Einstein--Maxwell solutions by removing the orbifold and conical singularities on the nodes and rods, and imposing the AF condition by forcing the two external rod vectors to coincide up to sign. 
\item This leads to a three dimensional family of AF instantons of Theorem \ref{theo0} which reduce
to the Chen--Teo AF Ricci flat instantons if $Q=0$.
\end{itemize}
The first two steps above can be implemented at the level  of the $SU(\infty)$ formulation as follows.
Przanowski and collaborators \cite{P1, P2} (see also \cite{Tod:2020ual, Araneda:2023xnv}) showed that a Ricci--flat metric  which is  strictly conformally K\"ahler (a.k.a. one sided type-$D$) necessarily admits a Killing vector, and locally can be put in the form 
\be
\label{introToda}
g=W h+W^{-1}(d\psi+\eta)^2, \quad h=e^u(dX^2+dY^2)+dZ^2, \quad W=\sigma Z\Big( 1-\frac{1}{2}Zu_Z\Big)
\ee
 for a constant $\sigma$,
where $u=u(X, Y, Z)$ satisfies the $SU(\infty)$--Toda equation
\be
u_{XX}+u_{YY}+{(e^u)}_{ZZ}=0 \label{TodaEquation}
\ee
and $\eta\in \Lambda^{1}(B)$ is determined by a 1st order linear PDE \eqref{modMonopoleA}. We shall show that the action of $SL(3,\R)$ from Step 2 results in a transformation
\be
u\rightarrow u'=u, \quad
W\rightarrow W'=W-\frac{1}{2}\sigma Q Zu_Z
\ee
(cf. \eqref{newWCKRFseed}--\eqref{parameterQ} with the choice \eqref{choicesconstants} and $Q=-q/\sigma$).
The new $\eta'$ is then found by solving a linear equation, and replacing $(W, \eta)$ by $(W', \eta')$
in \eqref{introToda} yields a family of Einstein--Maxwell metrics $g(Q)$ such that $g(0)=g$ is Ricci flat.

In \S\ref{sec:RiemannianEM} we introduce the Riemannian Einstein--Maxwell equations and their harmonic map formulation with the target space $X=SL(3,\R)/GL(2,\R)$, and prove Theorem \ref{theo1}. In \S\ref{sec:symmetries} we interpret the Riemannian Ehlers group as the group of projective transformations of $\RP^2$, and give an explicit harmonic map formulation of Theorem \ref{theo1} in terms of the Ernst matrix. In \S\ref{sec:toda} we impose the additional assumption of Hermiticity, and show how the Ehlers group acts on the solutions to the $SU(\infty)$ Toda equation. This leads to a proof of Theorem \ref{theo2}, as well as to an algorithm for charging a Ricci--flat metric. In \S\ref{sec:CT} we apply these theorems to the Chen--Teo orbifolds, and reproduce the AF Einstein--Maxwell instanton of \cite{AD25}. In \S\ref{sec:instanton} we use Tod's formulation \cite{Tod:2020ual} of toric Hermitian Einstein--Maxwell equations to explicitly construct new ALF (but not AF) Einstein--Maxwell instantons with three nodes. This is an example of a general construction of ALF Hermitian Einstein--Maxwell instantons \cite{ADL}. In \S\ref{sec:harmonic2} we present another harmonic map formulation of the Riemannian Einstein--Maxwell equations
under the assumption of toric symmetry. The presence of an additional Killing vector allows the 
construction
of a $3\times 3$ matrix satisfying the harmonic map equation directly from the Gram matrix of two commuting Killing vectors, and the invariant Maxwell
potential (see formula \eqref{NickEM}). We shall give two examples of this construction: the multi--centered Majumdar--Papapetrou instantons with centres lying on an axis, and  the scalar--flat K\"ahler Burns metric.

\subsection*{Acknowledgements}
This work was completed during the Simons Programme on Twistor Theory and its Applications held at the Institute of Mathematics of the Polish Academy of Sciences in Warsaw in September 2026. We are grateful to the participants of the programme, in particular to Alex Colling, James Lucietti and Paul Tod, for discussions. This research was supported by the Simons Foundation grant SFI-MPS-T-Institutes-00010825, and by the State Treasury funds under the project Organization of the Simons Semesters at the Banach Center -- New Energies in 2026--2028 (MNiSW/2025/DAP/491). BA is supported via the ERC Consolidator/UKRI Frontier grant TwistorQFT EP/Z000157/1.

\section{Riemannian Einstein--Maxwell equations}
\label{sec:RiemannianEM}

In this section, we shall formulate the Riemannian Einstein Maxwell equations in dimension four, with an emphasis on the interplay between self--duality
and the Einstein Maxwell energy momentum tensor. 
We shall then establish Theorem \ref{theo1} and bring up the link with classical projective geometry.
\subsection{Self--duality}\label{selfduality}
Let $(M, g)$ be an oriented Riemannian four--manifold with volume form $\mbox{vol}_g$. The Hodge endomorphism $\star_g:\Lambda^2(M)\rightarrow \Lambda^2(M)$ defined by
\[
\lambda\wedge\star_g \omega=g(\lambda, \omega)\mbox{vol}_g, \quad \forall \lambda\in \Lambda^2(M)
\]
satisfies ${\star_g}^2=Id$ and
induces the decomposition $\Lambda^2(M)={\Lambda^2}_+\oplus{\Lambda^2}_-$ given by
\[
\omega=\omega^++\omega^-, \quad \mbox{where}\quad
\omega^{\pm}=
\frac{1}{2}(\omega\pm\star_g \omega), \quad \star_g\omega^{\pm}=\pm \omega^{\pm}.
\]
The sections of the rank--3 sub--bundle $\Lambda^2_+$ are
called self--dual (SD) two--forms and the sections of $\Lambda^2_-$ are anti--self--dual (ASD) two--forms.
The Riemann curvature tensor of $g$ is skew--symmetric on the first and last pair of indices and so can be regarded as an endomorphism 
$\mathcal{R}$
of $\Lambda^2(M)$ which, under the Hodge decomposition, decomposes into blocks
\[ 
\mathcal{R} = \begin{pmatrix} C_+ +\frac{1}{12}s & \phi \\ \phi & C_- +\frac{1}{12}s \end{pmatrix}.
\]
The traceless endomorphisms  $C_\pm$  are SD and ASD Weyl tensors, $\phi$ is the traceless Ricci tensor
and $s$ is the scalar curvature.

\subsection{Einstein-Maxwell equations}
Let $A\in\Lambda^1(M)$ be the Maxwell potential with the Maxwell field $F=dA=F^++F^-$. The Einstein--Maxwell equations 
are \cite{LeBrun:2008kh}:
\begin{equation}\label{EMeqs}
s=0, \quad
\phi - 4F^{+}\circ F^{-} ={} 0, \quad
d\star_{g}F ={}0,
\end{equation}
where $\circ:\Lambda^2\otimes \Lambda^2\rightarrow \mbox{Sym}^2(TM^{\star})$ is defined by
$(\omega\circ \lambda) (X, X)=g(X\hook \omega, X\hook \lambda)$. This is not the usual form of the Einstein--Maxwell equations
found for example in \cite{Stephani:2003tm} but it is equivalent  to it by simple algebraic manipulations.
\begin{example}
Any Ricci--flat four--manifold with a closed self--dual two--form $\omega$ is Einstein--Maxwell with $F^+=\omega$ and $F^-=0$. This simple observation will play a key role in our construction in \S\ref{sec:RFseeds}.
\end{example}

\begin{example}[Scalar--flat K\"ahler manifolds]
\label{subSFC}
 A Riemannian manifold which is K\"ahler with a K\"ahler form $\kappa\in \Lambda^2_+$
and has vanishing scalar curvature is Einstein--Maxwell with 
\be
\label{flahertexample}
F^+=\kappa, \quad F^-=\frac{1}{4} 
\phi(J\cdot, \cdot)
\ee
where $J$ is the parallel complex structure of $\kappa$. This was first pointed out by Flaherty 
\cite{Flaherty78}.  As an example consider the Burns metric \cite{Lebrun88} expressed in terms of the left--invariant
$1$--forms on $SU(2)$
\begin{eqnarray}
\label{burns}
g&=&dR^2+\frac{1}{4}R^2({\sigma_1}^2+{\sigma_2}^2+{\sigma_3}^2)+\frac{1}{4}m^2({\sigma_1}^2+{\sigma_2}^2), \quad m=\mbox{const,}\\
F^{\pm}&=&dA^{\pm},\quad \mbox{where}\quad
A^+=
\frac{1}{4}(R^2+m^2)\sigma_3, \quad A^-=\frac{m^2}{8(R^2+m^2)}\sigma_3.\label{burnspot}
\end{eqnarray}
Here $\sigma_3=d\tau+\cos\theta d\phi$, ${\sigma_1}^2+{\sigma_2}^2=d\theta^2+\sin^2\theta d\phi^2$ (cf. \S\ref{sec:harmonic2}), and the orientation is
$\mbox{vol}_g\propto -dR\wedge d\tau\wedge d\theta\wedge d\phi$. Then $F^+=\kappa$ is the K\"ahler form, and $F^-=\frac{1}{4}\rho$, where $\rho=\frac12 d\big(\frac{m^2}{R^2+m^2}\sigma_3\big)$ is the Ricci form.
\end{example}
\vskip5pt
\begin{defi}
A complete, regular non--compact Einstein--Maxwell four--manifold is called a gravitational instanton if
\be\label{instanton_cods}
\int_M {|\mathcal R|_g}^2\mbox{vol}_g< \infty, \quad \int_M {|F|_g}^2 \mbox{vol}_g< \infty.
\ee
Moreover it is called asymptotically locally flat (ALF) if it approaches an $S^1$--bundle over $S^2$ at infinity
\[
g \, \to \,  (d\tau+2n\cos{\theta}d\phi)^2+dr^2+r^2(d\theta^2+\sin^2{\theta}\,d\phi^2) 
\qquad \text{as } \, r\to\infty.
\]
If the $S^1$ bundle is trivial (so that $n=0$) then the instanton is called
asymptotically flat (AF).
\end{defi}
In particular, the volume of a geodesic ball of radius $R$ in an ALF instanton grows like $R^3$.

The next two examples of Einstein--Maxwell instantons are analytic continuations of Lorentzian solutions and do not rely on self--duality.
\begin{example}[Reissner--Nordstr\"om instanton]
\label{sec:RN}
Historically
the first example of a solution to the Lorentzian Einstein--Maxwell equations was the 
Reissner–Nordstr\"om (RN) metric \cite{Reisnerr}
\begin{eqnarray}
g&=&f^{-1}dr^2-f d t^2
+r^2d\Omega^2,\quad A=\frac{Q}{r}dt, \quad\mbox{where}\quad  d\Omega^2=
d\theta^2+\sin^2{\theta}d\phi^2 \label{RNmetric} \\
f&=& 1-\frac{2m}{r}+\frac{Q^2}{r^2}=
\frac{1}{r^2}(r-r_+)(r-r_-), \quad
r_{\pm}=m\pm\sqrt{m^2-Q^2}, \quad |Q|\leq m. \nonumber
\end{eqnarray}
It admits removable singularities at the outer event horizon $r=r_+$,
and at the inner Cauchy horizon
 $r=r_-$ , as well as an  essential singularity at $r=0$. The
RN instanton is obtained by an analytic continuation $t=i\tau, F\rightarrow  \star F,  r_+<r<\infty$.
Expanding  near $r=r_+$ shows that this metric is regular as long as the Euclidean time is periodic
$\tau\sim \tau+\frac{2\pi}{\kappa_+}$
\[
 g\sim d\rho^2+  {\kappa_+}^2 \rho^2 d\tau^2+{r_+}^2d\Omega^2,\quad\mbox{where}\quad
\kappa_+=\frac{1}{2}f'(r_+),\quad \rho^2=
2\frac{r-r_+}{ \kappa_+}.
\]
The special $Q=0$ case of \eqref{RNmetric} is the Ricci flat Schwarzschild instanton with $\tau\sim
\tau+8\pi m$. Another special case $|Q|=m$ is the  extremal RN instanton where $\tau$ does not have to be periodic and $M=\mathbb{H}^2 \times S^2$
near $r=m$,
\[
g\sim  \frac{(r-m)^2}{m^2} d\tau^2+
\frac{m^2}{(r-m)^2} dr^2+m^2d\Omega^2, \quad\text{where}\quad
\rho=m^2/(r-m).
\]
\end{example}

\begin{example}[IWP Instantons \cite{Yuille}]\label{ex:IWP}
This is a class of solutions depending on two harmonic functions $U_\pm$ on $\R^3$
\begin{eqnarray}
\label{IWPmetric}
g&=&\frac{1}{\tU\ttU}(d\tau+\omega)^2+\tU\ttU d {\bf x}^2, \quad\text{where}\quad
 d\omega=\ttU \star_3 d \tU-\tU\star_3d\ttU\\
F&=&\frac{1}{2}\tU\ttU\star_3 d(\tU^{-1} +\ttU^{-1})-\frac{1}{2}d(\tU^{-1}-{\ttU}^{-1})\wedge (d\tau+\omega)
\end{eqnarray}
where $\star_3$ is the flat Hodge star on $\R^3$ (orientation $dx\wedge dy\wedge dz$).
The instanton condition (\ref{instanton_cods}) holds only if $U_{\pm}$ are multi--centered fundamental solutions, and in this case \eqref{IWPmetric} can be characterised as the most general EM 
instantons with super-covariantly constant Killing spinor \cite{DH}.
The case when $U_+=U_-$ has a single centre gives the extreme RN instanton (Example \ref{sec:RN}). 
\end{example}

\subsection{Harmonic maps I: the Riemannian Ernst equation}
\label{sec:harmonicmapsI}

Let $(M, g, A)$ be a solution to the Einstein--Maxwell equations \eqref{EMeqs} with an isometry group $\R$ or $U(1)$ generated by a Killing vector $K$ such that
\begin{align}\label{isometry}
{\mathcal L}_K g=0, \quad {\mathcal L}_K F=0.
\end{align}
The space of orbits of $K$ in $M$ is a 3--dimensional Riemannian manifold $B$ with the metric $h$ defined by
\begin{align}\label{4metric}
 g = f^{-1}(K^{\flat}\otimes K^{\flat}+h), \quad \mbox{where} \quad f=|K|^{2}_{g}, \quad
 K^{\flat}=g(K, \cdot).
\end{align}
\begin{proof}[Proof of Theorem \ref{theo1}]
The Einstein--Maxwell equations \eqref{EMeqs} are the integrability conditions for the existence of four
real--valued functions (called the Ernst potentials) $\E^{\pm},\Phi^{\pm}$ on $M$ defined by\footnote{Our convention for the Hodge dual is as follows: if $\alpha$ is a $p$-form on an $n$-manifold $(M,g)$, its dual is $(\star_{g}\alpha)_{b_1...b_{n-p}}=\frac{1}{p!}g^{a_1c_1}...g^{a_pc_p}\varepsilon_{c_1...c_p b_1...b_{n-p}}\alpha_{a_1...a_{p}}$. For example, for $n=4$ and $p=3$ we have $(\star_{g}\alpha)_{a}=\frac{1}{3!}\varepsilon^{bcd}{}_{a}\alpha_{bcd}$. \label{footnote:dual}} 
\begin{align}\label{Ernstpotentials}
d\Phi^{\pm} = 2 K \lrcorner\, F^{\pm}, 
\qquad 
d\E^{\pm} = \tfrac{1}{2}(df \, \mp \star_{g}K^{\flat}\wedge dK^{\flat}) + \Phi^{\mp}d\Phi^{\pm}.
\end{align}
The potentials are defined locally and only up to integration constants. We shall fix one of the integration constants so that $\E^{+}+\E^{-}-\Phi^{+}\Phi^{-}=f$.

To show \eqref{Ernstpotentials}, for the first equation use the facts that ${\mathcal L}_K F^{\pm}=0$ and $dF^{\pm}=0$ to deduce $d(K\lrcorner\,F^{\pm})=0$. For the second equation, define $S^{\pm}=\frac{1}{4}(dK^{\flat}\pm \star_{g}dK^{\flat})$. One finds $K\lrcorner S^{\pm} = -\frac{1}{4}(df\pm\chi)$, where $\chi:=-\star_{g}K^{\flat}\wedge dK^{\flat}$ is the twist 1-form (in abstract indices, $\chi_{a}=\varepsilon_{abcd}K^{b}\nabla^{c}K^{d}$). The Einstein-Maxwell equations imply that the 2-forms $G^{\pm}=S^{\pm}-\Phi^{\mp}F^{\pm}$ are closed. The potentials $\E^{\pm}$ are then defined by $K\lrcorner G^{\pm}=-\frac{1}{2}d\E^{\pm}$.

It can be verified by an explicit calculation that Einstein-Maxwell equations imply the following system which we call the Ernst equations:
\begin{subequations}\label{ErnstEq}
\begin{align}
f \Delta_{h} \E^{\pm} ={}& 2 \langle d\E^{\pm}, d\E^{\pm}-\Phi^{\mp}d\Phi^{\pm}\rangle_{h},  \\
f \Delta_{h} \Phi^{\pm} ={}& 2 \langle d\Phi^{\pm}, d\E^{\pm}-\Phi^{\mp}d\Phi^{\pm}\rangle_{h}, \\
Ric_{h} ={}& \frac{2}{f^2}(d\E^{+}-\Phi^{-}d\Phi^{+})\odot (d\E^{-}-\Phi^{+}d\Phi^{-}) + \frac{2}{f}d\Phi^{+}\odot d\Phi^{-}, \label{Ricci3metric}
\end{align}
\end{subequations}
where $Ric_{h}$, $\Delta_{h}$ and $\langle\cdot,\cdot\rangle_{h}$ are the Ricci tensor, Laplacian, and inner product of $h$. 

Conversely, given a solution $(\E^{\pm}, \Phi^{\pm},h)$ to the Ernst equations \eqref{ErnstEq}, one can reconstruct a 4-metric $g$ and 2-form $F=F^{+}+F^{-}$ satisfying the Einstein--Maxwell equations \eqref{EMeqs} by
\begin{subequations}\label{reconstruction}
\begin{align}
g ={}& f(d\psi+\eta)^2+f^{-1}h, \\ 
F^{\pm} ={}& \tfrac{1}{2}\left[(d\psi+\eta)\wedge d\Phi^{\pm} \pm f^{-1}\star_{h}d\Phi^{\pm} \right], \\
f ={}& \E^{+} + \E^{-} - \Phi^{+}\Phi^{-}, \\
d\eta ={}& - f^{-2}\star_{h}\left[ d(\E^{+}-\E^{-})+\Phi^{+}d\Phi^{-}-\Phi^{-}d\Phi^{+} \right], \label{d1form}
\end{align}
\end{subequations}
where $\star_{h}$ is the Hodge dual with respect to $h$, and the 1-form $\eta$ is found by integrating \eqref{d1form}. The expressions \eqref{reconstruction} can be deduced from \eqref{Ernstpotentials} and \eqref{4metric}. 
To show \eqref{d1form} one proceeds as follows. Consider the twist 1-form $\chi=-\star_{g}K^{\flat}\wedge dK^{\flat}$. Using that $\star_{g}{}^2=-Id$ on 3-forms, we have $\star_{g}\chi=K^{\flat}\wedge dK^{\flat}$, which leads to 
\[
K\lrcorner\star_g\chi = f dK^{\flat} + K^{\flat}\wedge df.
\]
The left hand side is $K\lrcorner\star_g\chi =\chi^{\sharp}\lrcorner(-K\lrcorner\,\varepsilon)$. (In abstract indices, $K^{b}\varepsilon_{abcd}g^{ae}\chi_{e}$.)
Now note that, if the volume forms of $(M,g)$ and $(B,h)$ are respectively $\varepsilon$ and $\tilde\varepsilon$, it holds $\varepsilon=f^{-2}K^{\flat}\wedge\tilde\varepsilon$. This implies that $K\lrcorner\,\varepsilon = f^{-1}\tilde\varepsilon$, and therefore $K\lrcorner\star_g\chi=-\star_{h}\chi $. On the other hand, we have $K^{\flat}=f(d\psi+\eta)$, thus $dK^{\flat}=df\wedge f^{-1}K^{\flat}+fd\eta$, and so $f dK^{\flat} + K^{\flat}\wedge df = f^2 d\eta$. Hence we get $d\eta=-f^{-2}\star_{h}\chi$. Now, from \eqref{Ernstpotentials} we have $d\E^{\pm}=\frac{1}{2}(df\pm\chi)+\Phi^{\mp}d\Phi^{\pm}$, which leads to $\chi = d(\E^{+}-\E^{-})+\Phi^{+}d\Phi^{-}-\Phi^{-}d\Phi^{+}$. Putting everything together, \eqref{d1form} follows.

The Ernst potentials are local coordinates on a four--manifold $(X, G)$, where $G$ is a (2, 2) signature metric arising as follows: 
Let $\Psi:B\to X$ assign the values of the Ernst potentials to any point of $B$. In local coordinates, $\Psi^{\alpha}=(\Phi^{+},\E^{+},\Phi^{-},\E^{-})$. The Ernst equations \eqref{ErnstEq} are the Euler-Lagrange equations of the Lagrangian density
\begin{align}\label{LagrangianM}
\sqrt{\det (h)}(s_h + 2|d\Psi|^2 ),
\end{align}
where $s_h$ is the Ricci scalar of $h$ and we defined  
\begin{align}\label{dPsi}
|d\Psi|^2 \equiv{}& \Tr_{h}(\Psi^{*}G) = G_{\alpha\beta}h^{ab}\partial_{a}\Psi^{\alpha}\partial_{b}\Psi^{\beta},
\end{align}
where the tensor field $G$ is a split-signature metric on $X$, deduced from \eqref{Ricci3metric}:
\begin{align}\label{metricD1}
G = f^{-2} \left( \Phi^{+}d\Phi^{-}d\E^{+}+\Phi^{-}d\Phi^{+}d\E^{-}-(\E^{+}+\E^{-})d\Phi^{+}d\Phi^{-}-d\E^{+}d\E^{-} \right)
\end{align}
with $f={\mathcal E}^+ +{\mathcal E}^-- {\Phi^+}{\Phi^-}$.  This metric has signature $(2, 2)$, is 
Einstein with non--zero scalar curvature, 
and has anti--self--dual  Weyl curvature. It admits an isometric action of $SL(3, \R)$. It therefore has to be isometric to the metric \cite{Ddans1, Ddans2}
on the  symmetric space $X=SL(3, \R)/GL(2, \R)$.
The  explicit coordinate transformation between these two metrics 
has its roots in classical geometry of the projective plane, where $X$ is identified with
$
\RP^2\times {\RP^2}_*\setminus{\Delta}
$
and the  {\em diagonal} $\Delta$ is the set of all incident pairs $(P, L)$,
where $P\in \RP^2$ is a point
and $L\subset \RP^2$ is a line (and so a point in the dual space ${\RP^2}_*$) such that $P\in L$.
The conformal structure on $X$ is defined by declaring two points $p=(P, L)$ and 
$\tilde{p}=(\widetilde{P}, \widetilde{L})$ in  $X$ to be null separated iff there exists a line in $\RP^2$ containing the three points
$(P, \widetilde{P}, L\cap \widetilde{L})$.   This condition is $(L\cdot P)
(\widetilde{L}\cdot \widetilde{P})-(\widetilde{L}\cdot P)(L\cdot \widetilde{P})=0$, where $L\cdot P\equiv L_1P^1+L_2P^2+L_3P^3$ is the pairing between a point and a line
with homogeneous coordinates 
\[
P=[P^1, P^2, P^3]^{T}, \quad L=[L_1, L_2, L_3].
\]
The action $(P,L) \to (P',L')=(\mathbf{A}P, L\mathbf{A}^{-1})$ 
of $SL(3,\mathbb{R})$ on $X$ is transitive, thus $X$ is a homogeneous space, and can be identified with the quotient of $SL(3,\mathbb{R})$ by the stabiliser of a point
\begin{align}\label{spaceM}
X \cong SL(3,\mathbb{R}) / GL(2,\mathbb{R}).
\end{align}
Setting $\widetilde{P}=P+dP, \widetilde{L}=L+dL$ yields the infinitesimal null separation condition
\begin{align}\label{gdansmetric}
G=
(L\cdot P)^{-1} dL\cdot dP-(L\cdot P)^{-2}(L\cdot dP)(dL\cdot P)
\end{align}
where $L\cdot P\neq 0$ as $(P, L)$ are not incident. The metrics (\ref{metricD1}) and 
(\ref{gdansmetric}) are equivalent by
\be
\label{projectivePL}
P=[\Phi^-, \E^-, 1]^{T}, \quad L=[-\Phi^+, 1, \E^+],   \quad\mbox{so that}\quad L\cdot P=f.
\ee
\end{proof}

\subsection{Submanifolds and geodesics}

Any solution to the Einstein--Maxwell equations with an isometry \eqref{isometry} gives rise to a map $\Psi$ between the Riemannian 3--manifold $(B, h)$ and the pseudo--Riemannian manifold $(X, G)$. The dimension of the image of this map and the pull back of the metric $G$ to $B$ 
depend on the isometry group of the Einstein--Maxwell 4--manifold, as well as the field equations on $(M, g)$.

For example, toric Einstein--Maxwell instantons correspond to two--dimensional surfaces in $X$. Other interesting cases are detailed below. 

\subsubsection{Ricci-flat metrics}
This case corresponds to submanifolds of ${X}$ given by $\Phi^+=0$ or 
$\Phi^-=0$. The symmetric space metric \eqref{metricD1}  reduces to a constant curvature metric
on two--dimensional anti-de-Sitter space
\be
\label{H2metric}
G=-\frac{1}{(\E^+ +\E^-)^2}d\E^+d\E^-=dx^1d\zeta_1+
(\zeta_1 dx^1)^2
\ee
with the boundary given by $\E^++\E^-=0$, where $x^1=\E^-$, $\zeta_1=f^{-1}$. (On $\{\Phi^-=0\}$ the restriction of $G$ is degenerate along $\partial_{\Phi^+}$, and \eqref{H2metric} is the induced metric on the quotient.) The Ernst matrix 
\begin{eqnarray*}
E&=&\frac{1}{f} \begin{pmatrix}
1&-\psi\\
-\psi&\psi^2-f^2
\end{pmatrix}, \quad \mbox{where}\\
f&=&g(K, K)=\E^+ + \E^-,  \quad 
d\psi=-\star_g K^\flat\wedge dK^\flat, \quad \psi=\E^+-\E^-
\end{eqnarray*}
solving the Yang equation\footnote{This is the matrix which, when evaluated at the rod $r=0$, gives rise to the twistor patching matrix \cite{Tod:2024zpa}.}  (\ref{JEQ}) with $\det{E}=-1$
gives rise, via the usual symmetric space expression $\mbox{Tr}([E^{-1}dE]^2)$ to a constant multiple of
the metric (\ref{H2metric}).

\subsubsection{Spherical symmetry}\label{sec:spherical}
Solutions of Einstein--Maxwell equations with $SO(3)$ isometry group acting with two--dimensional orbits give rise to curves in $(X,  G)$ given by
$r\rightarrow \Psi^{\alpha}(r)$, where $r$ parametrises the orbits of the $SO(3)$ action in $(M, g)$. In this case the $G$--dependent part $|d\Psi|^2$ of the Lagrangian (\ref{LagrangianM})  is the geodesic Lagrangian of $G$. Therefore the corresponding curves in $X$ are geodesics. This is true
for the two--parameter family of Reissner–Nordstr\"om gravitational instantons, example \ref{sec:RN}. Extreme RNs
correspond to null geodesics.

\subsubsection{$\alpha$- and $\beta$-surfaces in $X$}
For the IWP solutions the metric $h=d{\bf x}^2$ is flat, so \eqref{Ricci3metric} gives $\Psi^*G=0$: the image of $\Psi$ is totally null, and hence at most two--dimensional, in $(X,G)$. There are two types of such surfaces: $\alpha$ and $\beta$ in Penrose's twistor terminology. 
The $\alpha$--surfaces in ${X}$ correspond
to pairs $(P, L)$ such that $P$ lies on a fixed line $l$ in
$\RP^2$ and $L$ goes through a fixed point $p$ such that $(l, p)$ are incident.
They form a 3--parameter family: the twistor space of $(X,G)$. There
are also two 2--parameter families of $\beta$--surfaces:
a fixed point $P$ and all lines $L$ not through $P$, and a fixed line $L$ and all points $P$ not on $L$.

We illustrate this on the Majumdar--Papapetrou class $U_+=U_-=U$, using the potentials \eqref{AMP} and $d\Phi^\pm=2K\lrcorner F^\pm$. We find
\[
\Phi^{\pm}=\mp  U^{-1}, \quad \E^{\pm}=0, \quad 
P=[U^{-1}, 0, 1]^{T}, \quad L=[U^{-1}, 1, 0].
\]
Then $(P, L)$ lies on an $\alpha$--surface defined by
\[
l=[0, 1, 0], \quad p=[0, 0, 1]^{T}, \quad\mbox{as}\quad l\cdot P=L\cdot p=l\cdot p=0.
\]
Thus for every MP solution the image of $\Psi$ is the same null curve $s\mapsto ([s,0,1]^{T},[s,1,0])$, $s=U^{-1}$, contained in this $\alpha$--surface; a genuinely two--dimensional image requires $U_+\neq U_-$.
This curve is the null geodesic of the extreme RN instanton (\S\ref{sec:spherical}), and it is not an intersection of an $\alpha$--surface with a $\beta$ surface described above. The corresponding null direction is defined by a non--Frobenius integrable section of 
${\Lambda^2}_-(X)$.

\section{The Ehlers group from the projective plane}
\label{sec:symmetries}

In the Lorentzian case, the Ernst equations have `hidden symmetries' that allow one to generate new solutions from the known ones by applying $SU(2, 1)$ transformations to the Bergmann manifold of Ernst potentials, 
see e.g. \cite{Stephani:2003tm,Kinnersley, Breitenlohner:1987dg}.
In the Riemannian setup the internal manifold of the Ernst potential  is the symmetric space 
$X=SL(3, \R)/GL(2, \R)$,  and the Ehlers group is $SL(3, \R)$.

\begin{prop}
Let $(\E^{\pm},\Phi^{\pm},h)$ be a solution to the Ernst equations \eqref{ErnstEq}, and define 
\begin{subequations}\label{TransfErnstPotentials}
\begin{align}
\Phi'^{-} ={}& \frac{A_{11}\Phi^{-} + A_{12}\E^{-} + A_{13}}{A_{31}\Phi^{-} + A_{32}\E^{-}+A_{33}} \\
\E'^{-} ={}& \frac{A_{21}\Phi^{-} + A_{22}\E^{-} + A_{23}}{A_{31}\Phi^{-} + A_{32}\E^{-}+A_{33}} \\
\Phi'^{+} ={}& \frac{(A_{23} A_{32} - A_{22} A_{33}) \Phi^{+} + (-A_{22} A_{31} + A_{21} A_{32}) \E^{+} + A_{23} A_{31} - A_{21} A_{33}}{ (A_{13} A_{32} - A_{12} A_{33})\Phi^{+} + (-A_{12} A_{31} + A_{11} A_{32}) \E^{+} + A_{13} A_{31} - A_{11} A_{33} } \\
\E'^{+} ={}& \frac{(A_{12} A_{23} - A_{13} A_{22}) \Phi^{+} + (A_{12} A_{21} - A_{11} A_{22}) \E^{+} + A_{11} A_{23} - A_{13} A_{21}}{ (A_{13} A_{32} - A_{12} A_{33})\Phi^{+} + (-A_{12} A_{31} + A_{11} A_{32}) \E^{+} + A_{13} A_{31} - A_{11} A_{33} }
\end{align}
\end{subequations}
where $A_{ij}$, $i,j=1,2,3$ are real constants. Then $(\E'^{\pm},\Phi'^{\pm},h')$, with $h'=h$, is a new solution to the Ernst equations \eqref{ErnstEq}.
\end{prop}

\begin{proof}
Recall from section \ref{sec:harmonicmapsI} that we have the $SL(3,\mathbb{R})$ action on $X$
\begin{align}\label{SL3Raction1}
(P,L) \to (P',L')=(\mathbf{A}P, L\mathbf{A}^{-1})
\end{align}
which preserves $L\cdot P=f$. Then \eqref{TransfErnstPotentials} is simply the projectivisation (\ref{projectivePL}): 
\begin{equation}
\begin{aligned}
\label{SL3Raction2}
\Phi^{-}&=&P^1/P^3\rightarrow {P'}^1/{P'}^3 ={\Phi'}^{-},
\quad 
\E^{-}=P^2/P^3\rightarrow {P'}^2/{P'}^3={\E'}^{-},\\
\Phi^{+}&=&-L_1/L_2 \rightarrow -{L'}_1/{L'}_2={\Phi'}^{+},
\quad
\E^{+}=L_3/L_2\rightarrow {L'}_3/{L'}_2={\E'}^{+}. 
\end{aligned}
\end{equation}
\end{proof}


Starting from a solution $(\E^{\pm},\Phi^{\pm},h)$ to the Ernst equations \eqref{ErnstEq}, the new fields $(\E'^{\pm},\Phi'^{\pm},h'=h)$ given by \eqref{TransfErnstPotentials} produce a new solution, from which one can in turn construct a new solution $(M', g', F')$ to the Einstein-Maxwell equations using equations 
(\ref{reconstruction}) with $(f, \eta, \E^{\pm}, \Phi^{\pm})$ replaced by $(f', \eta', \E'^{\pm}, \Phi'^{\pm})$.
In \S\ref{sec:RFseeds} we shall apply it to Ricci--flat solutions with $\Phi^-=0$ to generate solutions
with $\Phi^{\pm}\neq 0$ which are therefore Einstein--Maxwell. 
The Ehlers transformations preserving the Einstein condition $\Phi^-=0$ are of the form \eqref{TransfErnstPotentials} with
$ A_{12}=A_{13}=0$. This reduces the 8--dimensional projective group to the $6$--dimensional affine group.

\subsection{The Ernst matrix}
\label{sec:Ernstmatrix}

Let $P$ and $L$ be as in \eqref{projectivePL}, with $P$ a column and $L$ a row vector, so that $L\cdot P=f$ and $\Pi:=P\otimes L/(L\cdot P)$ is a rank-one projector. Define 
\begin{align}\label{ErnstmatrixEM}
E^{i}{}_{j} = 2\frac{P^{i}L_{j}}{L\cdot P}-\delta^{i}{}_{j} 
 = \frac{1}{f}
 \begin{pmatrix} 
 -(\E^{+}+\E^{-}+\Phi^{+}\Phi^{-}) & 2\Phi^{-} & 2\E^{+}\Phi^{-} \\
 -2\E^{-}\Phi^{+} & \E^{-}-\E^{+}+\Phi^{+}\Phi^{-} & 2\E^{+}\E^{-} \\
 -2\Phi^{+} & 2 & \E^{+}-\E^{-}+\Phi^{+}\Phi^{-}
 \end{pmatrix}.
\end{align}
Then $E^2=\mathbb{I}$, $\det E=1$, and a calculation shows that 
\begin{align}\label{sigmamodel}
G = -\frac{1}{8}{\rm Tr}[(E^{-1}dE)^{2}],
\end{align}%
where $G$ is the metric on $X=SL(3,\R)/GL(2,\R)$ defined in \eqref{metricD1}. The Ernst matrix \eqref{ErnstmatrixEM} has several useful properties:

\begin{itemize}
\item It depends only on four independent degrees of freedom, i.e. the Ernst potentials $\E^{\pm},\Phi^{\pm}$.
\item Since $E^2=\mathbb{I}$, the map $\Psi\mapsto E$ is the Cartan embedding of the symmetric space $X$ in $SL(3,\R)$, whose image (the conjugacy class of ${\rm diag}(1,-1,-1)$) is totally geodesic. Hence the harmonic map equations (\ref{ErnstEq}a,b) are equivalent to $d\star_h(E^{-1}dE)=0$. With toric symmetry this becomes
\begin{align}\label{JEQ2}
 d(\rho\star_2 E^{-1}dE) = 0
\end{align}
where $\star_2$ is the Hodge star of the 2-metric $d\rho^2+dz^2$. In $(\rho,z)$ coordinates, eq. \eqref{JEQ2} is simply the Yang equation \eqref{JEQ}
\begin{align}\label{JEQ3}
\rho^{-1}\p_\rho(\rho E^{-1}\p_\rho E)+\p_z(E^{-1}\p_z E)=0.
\end{align}
\item The Ehlers transformations \eqref{TransfErnstPotentials} correspond to 
\begin{align}\label{EhlersErnst}
 E \to \mathbf{A}E\mathbf{A}^{-1}, \qquad \mathbf{A}\in SL(3,\R)
\end{align}
with $\mathbf{A}$ as in \eqref{SL3Raction1}, since $(P,L)\to(\mathbf{A}P,L\mathbf{A}^{-1})$ preserves $L\cdot P$.
\item It follows from the definition \eqref{ErnstmatrixEM} that $E^2=\mathbb{I}$ and ${\rm Tr}\,E=-1$. Conversely, let $E'$ be a $3\times3$ real matrix satisfying 
\begin{align}\label{conditionsE'}
E'^2=\mathbb{I}, \qquad {\rm Tr}\,E'=-1. 
\end{align}
Then $\Pi'=\frac12(E'+\mathbb{I})$ is a projector of trace one, hence of rank one, and there exist 3-vectors $P'$, $L'$, defined only up to scale, such that 
\begin{align}\label{Eprime}
E'^{i}{}_{j} = 2\frac{P'^{i}L'_{j}}{L'\cdot P'}-\delta^{i}{}_{j} \, .
\end{align}
\end{itemize}
These properties imply that, given a solution $E'$ to \eqref{JEQ3}, obtained e.g. via a hidden symmetry transformation \eqref{EhlersErnst}, the conditions for it to define a new Einstein-Maxwell geometry are precisely \eqref{conditionsE'} (since, in that case, $E'$ will take the form \eqref{Eprime} and so we can read off the Ernst potentials and reconstruct the geometry via \eqref{reconstruction}).

\section{K\"ahler geometry and $SU(\infty)$ Toda equation}
\label{sec:toda}

The gravitational instantons of Theorem \ref{theo0} are conformally K\"ahler. A conformally K\"ahler Einstein--Maxwell metric whose self--dual Maxwell field is the K\"ahler form and whose Ricci tensor is $J$--invariant (Theorem \ref{thmACG}) is necessarily one--sided type $D$, and admits a Killing vector $\partial_{\psi}$ which also Lie derives the Maxwell field. Such metrics are locally of the form
\begin{align}\label{Todametric}
g=\frac{1}{W}(d\psi+\eta)^2+W[dZ^2+e^{u}(dX^2+dY^2)]
\end{align}
where  $u$ satisfies  the $SU(\infty)$--Toda equation \eqref{TodaEquation}, and
$(W, \eta)$ satisfy various versions of the $SU(\infty)$ Toda system (cf. \eqref{modTodasystem} and \eqref{Todasystem}). Comparing \eqref{Todametric} to \eqref{4metric} we see that we can identify
\begin{align}\label{fhToda}
 f =W^{-1}, \qquad h = d{Z}^2+e^{u}(dX^2+dY^2).
\end{align}
As we shall see, when we apply a generic transformation \eqref{TransfErnstPotentials} to a geometry of this form, in our cases of interest the new functions $\E'^{+}$ and $\Phi'^{+}$ will only depend on $Z$. Using \eqref{reconstruction} and \eqref{fhToda}, this implies that the new metric will be given by the following formulae:
\begin{subequations}\label{recToda}
\begin{align}
 g' ={}& \frac{1}{W'} (d\psi+\eta')^2 + W'\left[ d{Z}^{2}+e^{u}(d{X}^2+d{Y}^2) \right], \label{recgToda} \\ 
 W' ={}& (\E'^{+}+\E'^{-} - \Phi'^{+}\Phi'^{-})^{-1}, \label{recWToda} \\
 d\eta' ={}& - \left( W'_{X}d{Y}\wedge d{Z}+W'_{Y} d{Z}\wedge d{X} + e^{u}\left[W'_{Z}+2W'^2(\E'^{+}_{Z}-\Phi'^{-}\Phi'^{+}_{Z})\right] d{X}\wedge d{Y} \right). \label{d1formprime}
\end{align}
\end{subequations}
To show \eqref{d1formprime} one proceeds as follows. Recall that \eqref{d1form} is $d\eta=-f^{-2}\star_{h}\chi$, with $\chi$ the twist 1-form. The latter can be written as $\chi=-df+2(d\E^{+}-\Phi^{-}d\Phi^{+})$. If $\E^{+},\Phi^{+}$ only depend on $Z$, then $d\E^{+}=\E^{+}_{Z}dZ$, $d\Phi^{+}=\Phi^{+}_{Z}dZ$, so $\chi=W^{-2}dW+2(\E^{+}_{Z}-\Phi^{-}\Phi^{+}_{Z})dZ$. Using $\star_{h}dZ=e^{u}dX\wedge dY$ and replacing all quantities by their primed versions gives \eqref{d1formprime}.

\subsection{Conformally K\"ahler structures}
\label{sec:CK}
The Riemannian manifold $(M, g)$ is strictly conformally K\"ahler (see e.g. \cite{DTkahler}) if there exists a non--constant function
$Z:M\rightarrow \R^+$ such that $(M, \hat{g}=Z^{-2}g)$ is K\"ahler with the K\"ahler form
$\hat{\kappa}$ and a parallel complex structure $J$.
The link between such manifolds and
solutions to the EM equations is provided by the following theorem.

\begin{theo}
[{\cite[Prop. 5]{ACG}}, \cite{Araneda:2023xnv}]\label{thmACG}
Let $(M, g)$ be a strictly conformally K\"ahler four manifold with vanishing scalar curvature 
and $J$--invariant Ricci--tensor: $\phi(J\cdot, J\cdot)=\phi$. Set 
\begin{align}\label{MaxwellFieldsCK}
F^{+}=\hat\kappa, 
\qquad F^{-} = \frac{Z^2}{4}\phi(J\cdot, \cdot)
\end{align}
Then $(M, g, F=F^++F^{-})$ satisfies the Einstein--Maxwell equations  \eqref{EMeqs} and admits an 
$F$--preserving Killing vector given by $K^{\flat}=J(dZ)$.
\end{theo}

An $SU(\infty)$ Toda formalism adapted to this setting was obtained in \cite{Araneda:2023xnv}.
Locally the function $Z$ can be extended to a coordinate system $(X, Y, Z, \psi)$ such that  the metric is \eqref{Todametric} and the K\"ahler form can be written as
\begin{align}
\hat{\kappa} ={}& Z^{-2} \left[ (d\psi+\eta)\wedge dZ+We^{u}dX\wedge dY \right], \label{KahlerformCK}
\end{align}
where the variables $(u,W,\eta)$ satisfy the $SU(\infty)$ 
Toda equation \eqref{TodaEquation} and:\begin{subequations}\label{modTodasystem}
\begin{align}
 0 ={}& W_{XX}+W_{YY}+\partial_{Z}[Z^{2}\partial_{Z}(Z^{-2}We^{u})], \label{modMonopoleW} \\
 d\eta ={}& - \left( W_{X}d{Y}\wedge d{Z} + W_{Y}d{Z}\wedge d{X} + Z^2\partial_{Z}(Z^{-2}We^{u}) d{X}\wedge d{Y} \right). \label{modMonopoleA}
\end{align}
\end{subequations}
The Ricci form $\mathcal{R}_{g}:=\phi(J\cdot,\cdot)$ can be shown \cite{Araneda:2023xnv} to be given by
\begin{align}
\mathcal{R}_{g} = -\frac{W}{Z^2}\left(\star_{h}d-K^{\flat}\wedge d \right)\frac{W_0}{W}, \quad\mbox{where}\quad W_0=Z\left( 1- \frac{Z}{2}u_{Z} \right)
\label{ricciformCK},
\end{align}
Since $(M, g, F)$ is Einstein-Maxwell and has a Killing field, we can use the method of section \ref{sec:symmetries} to generate new solutions. For this we shall need explicit expressions for the Ernst potentials:

\begin{prop}\label{prop:ErnstCK}
The Ernst potentials of $(M, g, F)$ are (up to integration constants)
\begin{equation}
\begin{aligned}\label{ErnstCK}
 \Phi^{+} = -\frac{2}{Z}, \quad  \E^{+} = -\frac{2c_2}{Z}, \quad
 \Phi^{-} = \frac{W_0}{2W} + c_2, \quad  \E^{-} = \frac{1}{W} - \frac{W_0}{ZW}
\end{aligned}
\end{equation}
where $c_2$ is an arbitrary constant.
\end{prop}

\begin{proof}
We start with the Maxwell potentials $\Phi^{\pm}$. Recall they are defined by $d\Phi^{\pm}=2K\lrcorner \,F^{\pm}$, cf. \eqref{Ernstpotentials}. Since $K=\partial_{\psi}$ and $F^{+}=\hat\kappa$, using \eqref{KahlerformCK} we find $\frac{1}{2} d\Phi^{+}=d(-Z^{-1})$, so the expression for $\Phi^{+}$ in \eqref{ErnstCK} follows. For $\Phi^{-}$, we use $F^{-} = \frac{Z^2}{4}\mathcal{R}_{g}$ and \eqref{ricciformCK}, 
which gives $\frac{1}{2}d\Phi^{-}=\frac{1}{4} d(\frac{W_0}{W})$ and thus we get the formula for $\Phi^{-}$ in \eqref{ErnstCK}. 

To find $\E^{\pm}$, we use the formula \eqref{Ernstpotentials} and compute the twist 1-form $\chi=-\star_{g}K^{\flat}\wedge dK^{\flat}$. Recalling that $\star_{g}{}^{2}=-Id$ on 3-forms, we have 
\begin{align}\label{dualtwist}
\star_{g}\chi = K^{\flat}\wedge dK^{\flat} = W^{-1}K^{\flat}\wedge d\eta,
\end{align}
where we used that $K^{\flat}=W^{-1}(d\psi+\eta)$. We can then replace the expression \eqref{modMonopoleA} for $d\eta$, and apply $\star_{g}$ to the result. This gives
\[
\chi = \frac{2W_0}{W}d(Z^{-1}) - d(W^{-1}).
\]
Therefore, we compute $\E^{\pm}$ from $d\E^{\pm}= \tfrac{1}{2}(df \pm \chi) + \Phi^{\mp}d\Phi^{\pm}$, recalling $f=W^{-1}$.
\end{proof}

\begin{theo}\label{thm:CK}
The $SL(3, \mathbb{R})$ transformations \eqref{TransfErnstPotentials} of the Einstein--Maxwell equations preserve the conformally K\"ahler condition. Their action on the $SU(\infty)$--Toda data is
$(u, W)\rightarrow (u', W')$ where $u'=u$ and
\begin{align}\label{newWCK}
W' = \frac{1}{Z}(k_1 + k_2 Z)\left[ k_3 W + k_4 Z \left(1-\frac{Zu_Z}{2} \right) 
+ k_5 \frac{Z u_Z}{2}  \right],
\end{align}
for some real constants $k_1, \dots,k_5$. 
If $k_2=0$, then $(M', g', F')$ is scalar-flat K\"ahler.
If $k_2\neq0$, then $(M', g', F')$ is strictly conformally K\"ahler.
\end{theo}

\begin{proof}
Replacing \eqref{ErnstCK} into the right hand side of \eqref{TransfErnstPotentials}, we find
\begin{align*}
 \Phi'^{-} ={}& \frac{2 A_{11} Z + 4 (A_{13} + A_{11} c_2) W +   (2 A_{12} - A_{11} Z) Zu_{Z}}
 {2 A_{31} Z + 4 (A_{33} + A_{31} c_2) W +  (2 A_{32} - A_{31} Z) Zu_{Z}} \\
  \E'^{-} ={}& 
 \frac{2 A_{21} Z + 4 (A_{23} + A_{21} c_2) W +   (2 A_{22} - A_{21} Z) Zu_{Z}}
 {2 A_{31} Z + 4 (A_{33} + A_{31} c_2) W +  (2 A_{32} - A_{31} Z) Zu_{Z}} \\
 \Phi'^{+} ={}& 
 \frac{2 A_{23} A_{32} + 2 A_{21} A_{32} c_2 - 2 A_{22} (A_{33} + A_{31} c_2) +(- A_{23} A_{31} + 
 A_{21} A_{33}) Z}
 {2 A_{13} A_{32} + 2 A_{11} A_{32} c_2 - 2 A_{12} (A_{33} + A_{31} c_2) - A_{13} A_{31} Z + 
 A_{11} A_{33} Z} \\
 \E'^{+} ={}& 
\frac{2 A_{13} A_{22} + 2 A_{11} A_{22} c_2 - 2 A_{12} (A_{23} + A_{21} c_2)+( - A_{13} A_{21} + 
 A_{11} A_{23}) Z}
 {-2 A_{32} (A_{13} + A_{11} c_2) + 
 2 A_{12} (A_{33} + A_{31} c_2) + (A_{13} A_{31} - A_{11} A_{33}) Z} 
\end{align*}
Recalling $W'=(\E'^{+}+\E'^{-}-\Phi'^{+}\Phi'^{-})^{-1}$ and using the above expressions for the transformed Ernst potentials, a calculation shows that $W'$ is given by \eqref{newWCK}, where
\begin{equation}\label{constantsnewW}
\begin{aligned}
k_1 ={}& \frac{1}{4 \det\mathbf{A}}[2 A_{13} A_{32} + 2 A_{11} A_{32} c_2 - 2 A_{12} (A_{33} + A_{31} c_2)] \\
k_2 ={}& \frac{1}{4 \det\mathbf{A}}(-A_{13} A_{31} + A_{11} A_{33}), \qquad
k_3 = 4 (A_{33} + A_{31} c_2), \qquad
k_4 = 2 A_{31}, \qquad
k_5 = 4 A_{32}
\end{aligned}
\end{equation}
where of course $\det\mathbf{A}=1$ if $\mathbf{A}\in SL(3,\R)$. Furthermore, one can check that 
\begin{align*}
e^{u}\left[W'_{Z}+2W'^2(\E'^{+}_{Z}-\Phi'^{-}\Phi'^{+}_{Z}) \right] = (k_1+k_2 Z)^{2}\partial_{Z}\left(\frac{W'e^{u}}{(k_1+k_2 Z)^2}\right).
\end{align*}
Replacing into \eqref{d1formprime}, this gives
\begin{align}\label{d1formprime1}
 d\eta' ={}& - \left[ W'_{X}d{Y}\wedge d{Z} + W'_{Y} d{Z}\wedge d{X} +  (k_1+k_2 Z)^{2}\partial_{Z}\left(\frac{W'e^{u}}{(k_1+k_2 Z)^2}\right) d{X}\wedge d{Y} \right].
\end{align}

If $k_2\neq0$, this can be rewritten as 
\begin{align}\label{d1formprime2}
d\eta' = -\frac{1}{k_2} \left[ W'_{X'} d{Y'}\wedge d{Z'} + W'_{Y'} d{Z'}\wedge d{X'} + Z'^2\partial_{Z'}(Z'^{-2}W'e^{u})d{X'}\wedge d{Y'} \right],
\end{align}
where 
\begin{align}
 X' = k_1+k_2 X, \qquad Y' = k_1+k_2 Y, \qquad Z' = k_1+k_2 Z.
\end{align}
Since $u$ solves the $SU(\infty)$ Toda equation \eqref{TodaEquation}, the identity \eqref{d1formprime2} implies that $(u,W',\eta')$ satisfy the modified Toda system. Therefore, the new Einstein-Maxwell solution $(M',g',F')$ is strictly conformally K\"ahler.

If $k_2=0$, then \eqref{d1formprime1} is the monopole equation corresponding to the scalar-flat K\"ahler Toda system given below (cf. \eqref{Todasystem}), which implies that in this case $(M',g',F')$ is scalar-flat K\"ahler.
\end{proof}

\subsubsection{Ricci-flat seeds}
\label{sec:RFseeds}

Here we show that, when we apply Theorem \ref{thm:CK} to a Ricci-flat seed, the action of a generic $SL(3,\mathbb{R})$ transformation only adds, up to scale, two new parameters: one can be identified with electromagnetic charge, and the other with NUT charge.
From \eqref{ricciformCK} we see that the metric is Ricci-flat iff $\frac{W_0}{W}=const$, that is 
\begin{align}\label{WRicciFlatCK}
 W = \sigma W_0
\end{align}
for some constant $\sigma$. Using $Z'=k_1+k_2 Z$ (for $k_2\neq0$), it is straightforward to see that \eqref{newWCK} becomes
\begin{align}\label{newWCKRFseed}
W'=\ell\, Z'\left(1-\frac{Z'u_{Z'}}{2}\right) + q \, \frac{Z'u_{Z'}}{2},
\end{align}
where we defined 
\begin{align}\label{parameterQ}
\ell:=k_3\sigma+k_4, \qquad 
q := k_1(k_3\sigma+k_4)+k_2k_5.
\end{align}
It follows that if $q=0$, the new solution is again Ricci-flat. This suggests identifying $q$ with (a multiple of) electromagnetic charge. The constant $\ell$ in \eqref{newWCKRFseed} can be regarded as a scaling, so we do not assign it a new physical/geometrical meaning. The other extra parameter arises from integrating \eqref{d1formprime1} to find $\eta'$, which suggests identifying it with NUT charge. We shall see an example below.

\begin{example}[Schwarzschild seed]
Consider the Euclidean Schwarzschild metric:
\begin{align}
g = (1-\tfrac{2m}{r})d\tau^2+(1-\tfrac{2m}{r})^{-1}dr^2+r^2(d\theta^2+\sin^2\theta d\phi^2)
\end{align}
where $m$ is a constant. The Toda variables can be computed to be (see e.g. \cite{Araneda:2023xnv}) $Z = r$, $dX=\frac{d\theta}{\sin\theta}$, $dY=d\phi$, $K = \partial_{\tau}$, $W=(1-\tfrac{2m}{r})^{-1}$, and $e^{u} = r(r-2m)\sin^2\theta$. The constant $\sigma$ in \eqref{WRicciFlatCK} is $\sigma=-1/m$. Using \eqref{recToda} and \eqref{newWCK}, the $SL(3,\R)$-transformed metric is found to be
\begin{equation}\label{chargedTN0}
\begin{aligned}
g' ={}& \frac{1}{W'}(d\tau+\eta')^2+W'dr^2+W' e^{u}\left(\frac{d\theta^2}{\sin^2\theta}+d\phi^2\right), \\
W' ={}& \frac{(k_1+k_2 r )[(k_3-k_4m+k_5) r - m k_5]}{r(r-2m)}, \\
\eta' ={}& [k_1(k_3-k_4m+k_5) + m k_2 k_5] \,\cos\theta\d\phi.
\end{aligned}
\end{equation}
This can be written in a more recognisable form as follows. To have a simpler final form it is convenient to set $k_2=1$ and $k_3-k_4 m+k_5=1$ (note from \eqref{chargedTN0} that this does not represent a restriction). Then the metric is
\begin{align}\label{chargedTN}
g' = \frac{\Delta}{R^2-N^2}(d\tau+2N\cos\theta d\phi)^2
+(R^2-N^2)\left( \frac{dR^2}{\Delta}+d\theta^2+\sin^2\theta d\phi^2 \right)
\end{align}
where 
\begin{equation}
\begin{aligned}
& R = r+\tfrac{1}{2}(k_1-mk_5), \qquad \Delta=R^2-2MR+N^2+C, \\ 
& M=\tfrac{1}{2}[k_1+m(2-k_5)], \qquad N=\tfrac{1}{2}(k_1+mk_5), \qquad C=-m^2q
\end{aligned}
\end{equation}
with $q$ the parameter introduced in \eqref{parameterQ}. We then recognise the metric \eqref{chargedTN} as the charged Taub-NUT/bolt solution with mass $M$, NUT-charge $N$, and $C$, which plays the role of the squared electromagnetic charge. Note that for $k_1=0$ one still has $N=\frac12 mk_5\neq0$ (if $mk_5\neq0$): the parameter $k_5$ generates both electromagnetic and NUT charge. It reduces to the Reissner-Nordstr\"om metric if $N=0$. Note also that if $m=0$ (i.e., if we use flat space as a seed), then the new metric \eqref{chargedTN} has $C=0$ and $M=N$, so it is the self-dual Taub-NUT solution.
\end{example}

\subsection{Scalar-flat K\"ahler surfaces}
\label{sec:SFK}
The formulation of \S \ref{sec:CK} applies to {\em strictly} conformally K\"ahler metrics. When the metric is scalar-flat K\"ahler, a separate treatment is required, which is what we shall do in this section. 

Let $(M,g,J)$ be a scalar-flat K\"ahler metric with a Killing field $K=\partial_{\psi}$ preserving the K\"ahler structure. Then, from the work of LeBrun \cite{LeBrun91}, the metric is given by \eqref{Todametric} and the K\"ahler form is
\begin{align}
\kappa ={}& (d\psi+\eta)\wedge d{Z} + We^{u}d{X}\wedge d{Y}, \label{kahlerformSFK}
\end{align}
where $u$ solves the Toda equation \eqref{TodaEquation} and $(W,\eta)$ satisfy the $SU(\infty)$ Toda system
\begin{subequations}\label{Todasystem}
\begin{align}
 0 ={}& W_{XX}+W_{YY}+(We^{u})_{ZZ}, \label{monopoleW} \\
 d\eta ={}& -\left[ W_{X}d{Y}\wedge d{Z} + W_{Y} d{Z}\wedge d{X} + (We^{u})_{Z} d{X}\wedge d{Y} \right]. \label{monopoleA}
\end{align}
\end{subequations}
The Ricci form can be computed using $\mathcal{R}_{g}=-i\partial\bar\partial u = \frac{1}{2}d(Jdu)$, which gives:
\begin{align}\label{ricciformSFK}
\mathcal{R}_{g} = \frac{W}{2}\left(\star_{h}d-K^{\flat}\wedge d \right)\frac{W_1}{W}, \quad W_1=u_Z.
\end{align}
As mentioned in Example \ref{subSFC}, Flaherty's work \cite{Flaherty78} showed that any scalar-flat K\"ahler 4-manifold satisfies the Einstein-Maxwell equations, with the Maxwell field given by \eqref{flahertexample}. Since in our case we have a Killing field $K$, we can apply $SL(3,\R)$ transformations to generate new solutions.

\begin{prop}
The Ernst potentials of $(M, g, J)$ are (up to integration constants)
\begin{equation}
\label{ErnstSFK}
 \Phi^{+} = 2Z, \quad  \E^{+} = 2c_2 Z, \quad
 \Phi^{-} = -\frac{W_1}{4W} + c_2, \quad   \E^{-} = \frac{1}{W} - \frac{ZW_1}{2W}.
\end{equation}
where $c_2$ is an arbitrary constant.
\end{prop}

\begin{proof}
Recall the Maxwell field $F^{+}=\kappa$, $F^{-}=\frac{1}{4}\mathcal{R}_{g}$.
We have $d\Phi^{+}=2K\lrcorner\, F^{+}=2\partial_{\psi}\lrcorner\,\kappa=2dZ$, which gives the first formula in \eqref{ErnstSFK}. Also, $d\Phi^{-}=2K\lrcorner\, F^{-}=\frac{1}{2}\partial_{\psi}\lrcorner\mathcal{R}_{g}=-\frac{1}{4}d(\frac{W_1}{W})$, where in the last equality we used \eqref{ricciformSFK}. This gives the formula for $\Phi^{-}$ in \eqref{ErnstSFK}. 

The computation of $\E^{\pm}$ is analogous to the one in the proof of Proposition \ref{prop:ErnstCK}. We need to find the twist 1-form $\chi=-\star_{g}K^{\flat}\wedge dK^{\flat}$. For this we use again \eqref{dualtwist}, but we now use the identity \eqref{monopoleA} for $d\eta$. This leads to 
\[
\chi = \frac{W_1}{W}dZ-d(W^{-1}).
\]
Recalling $d\E^{\pm}=\frac{1}{2}(df\pm\chi)+\Phi^{\mp}d\Phi^{\pm}$ and $f=W^{-1}$, we get the formulae for $\E^{\pm}$ in \eqref{ErnstSFK}.
\end{proof}

\begin{theo}\label{thm:SFK}
The $SL(3, \mathbb{R})$ transformations \eqref{TransfErnstPotentials} map a scalar-flat K\"ahler surface  $(M,g,J)$ to a conformally K\"ahler Einstein-Maxwell geometry $(M', g', F')$, with $(u, W)\rightarrow (u', W')$ where
\begin{align}\label{newWSFK}
u'=u, \quad W' = (k_2 - k_1 Z)\left[ k_3 W+k_5\left(1-\frac{Zu_Z}{2}\right) - k_4\frac{u_Z}{2}\right],
\end{align}
and the constants $k_1,...,k_5$ are given by \eqref{constantsnewW}. If $k_1=0$, then $(M',g',F')$ is again scalar-flat K\"ahler. If $k_1\neq0$, then $(M',g',F')$ is strictly conformally K\"ahler.
\end{theo}

\begin{proof}
Replacing \eqref{ErnstSFK} into the right hand side of \eqref{TransfErnstPotentials}, we get
\begin{align*}
\Phi'^{-} ={}& 
\frac{4 A_{12} + 4 (A_{13} + A_{11} c_2) W - (A_{11} + 2 A_{12} Z) u_{Z}}{4 A_{32} + 4 (A_{33} + A_{31} c_2) W - (A_{31} + 2 A_{32} Z) u_{Z}} \\
\E'^{-} ={}& 
\frac{4 A_{22} + 4 (A_{23} + A_{21} c_2) W - (A_{21} + 2 A_{22} Z) u_{Z} }
{4 A_{32} + 4 (A_{33} + A_{31} c_2) W - (A_{31} + 2 A_{32} Z) u_{Z}} \\
 \Phi'^{+} ={}& 
\frac{-A_{23} A_{31} + A_{21} A_{33} - 2 A_{32} (A_{23} + A_{21} c_2) Z + 2 A_{22} (A_{33} + A_{31} c_2) Z}{-A_{13} A_{31} + A_{11} A_{33} - 2 A_{32} (A_{13} + A_{11} c_2) Z + 2 A_{12} (A_{33} + A_{31} c_2) Z} \\ 
 \E'^{+} ={}& 
 \frac{A_{13} A_{21} - A_{11} A_{23} + 2 (A_{13} A_{22} + A_{11} A_{22} c_2 - A_{12} (A_{23} + A_{21} c_2)) Z}{-A_{13} A_{31} + A_{11} A_{33} - 2 A_{32} (A_{13} + A_{11} c_2) Z + 2 A_{12} (A_{33} + A_{31} c_2) Z}
\end{align*}
Using these identities in the formula $W'=(\E'^{+}+\E'^{-}-\Phi'^{+}\Phi'^{-})^{-1}$, after some calculations we get \eqref{newWSFK}, with the constants given by \eqref{constantsnewW}. We also have
\begin{align*}
e^{u}\left[W'_{Z}+2W'^2(\E'^{+}_{Z}-\Phi'^{-}\Phi'^{+}_{Z}) \right] 
= (k_2 - k_1 Z)^{2}\partial_{Z}\left(\frac{W'e^{u}}{(k_2 - k_1 Z)^2}\right).
\end{align*}
Replacing into \eqref{d1formprime}, this gives
\begin{align}\label{d1formprime1SFK}
 d\eta' ={}& - \left[ W'_{X}d{Y}\wedge d{Z} + W'_{Y} d{Z}\wedge d{X} +  (k_2 - k_1 Z)^{2}\partial_{Z}\left(\frac{W'e^{u}}{(k_2 - k_1 Z)^2}\right) d{X}\wedge d{Y} \right].
\end{align}

If $k_1\neq0$, this can be rewritten as 
\begin{align*}
d\eta' = -\frac{1}{k_1} \left[ W'_{X'} d{Y'}\wedge d{Z'} + W'_{Y'} d{Z'}\wedge d{X'} + Z'^2\partial_{Z'}(Z'^{-2}W'e^{u})d{X'}\wedge d{Y'} \right],
\end{align*}
where $X' = k_2 - k_1 X$, $Y' = k_2 - k_1 Y$, $Z' = k_2 - k_1 Z$. Since $u$ solves the $SU(\infty)$ Toda equation \eqref{TodaEquation}, we have that $(u,W',\eta')$ satisfy the modified Toda system. Therefore, the new Einstein-Maxwell solution $(M',g',F')$ is strictly conformally K\"ahler.

If $k_1=0$, then \eqref{d1formprime1SFK} is the monopole equation corresponding to the scalar-flat K\"ahler Toda system \eqref{Todasystem}. Thus, in this case $(M',g',F')$ is again scalar-flat K\"ahler.
\end{proof}

\subsubsection{Hyper-K\"ahler seeds}
Similarly to \S\ref{sec:RFseeds}, here we show that, when Theorem \ref{thm:SFK} is applied to a Ricci-flat seed, a generic $SL(3,\mathbb{R})$ transformation only adds, up to scale, electromagnetic and NUT charges. From \eqref{ricciformSFK}, we see that the metric is Ricci-flat iff 
\begin{align}\label{WRFSFK}
W=\sigma W_1 
\end{align}
for some constant $\sigma$. In this case, the metric is locally hyper-K\"ahler. As in \eqref{newWCKRFseed}, the monopole $W'$ of the new solution $(M',g',F')$ can be written more conveniently as follows. Setting $Z'=k_2-k_1 Z$ (for $k_1\neq0$), a short calculation using \eqref{WRFSFK} and \eqref{newWSFK} shows that 
\begin{align}
W' = \ell' Z'\left(1-\frac{Z'u_{Z'}}{2}\right)+q'\frac{Z' u_{Z'}}{2},
\end{align}
where
\begin{align}
\ell'= k_5, \qquad
q'= k_1(k_4-2k_3\sigma)+k_2k_5.
\end{align}
If $q'=0$, the new solution $(M',g',F')$ is Ricci-flat (but not necessarily hyper-K\"ahler), so we identify $q'$ with electromagnetic charge. The NUT charge arises when we integrate \eqref{d1formprime1SFK} to find $\eta'$.

\begin{example}
The Burns metric (\ref{burns})
can be put in the Toda form \eqref{Todametric}
with
\begin{eqnarray}
\label{transformtoda}
\eta=\eta_B&=&\frac{2}{1+X^2+Y^2}(YdX-XdY),
\quad 
\sigma_3 =d\tau+\eta_B , \quad {\sigma_1}^2+{\sigma_2}^2=
4\frac{dX^2+dY^2}{(1+X^2+Y^2)^2},
\nonumber\\ 
 Z&=&\frac{1}{4}R^2,\quad  u=u_B=\ln{\frac{4Z^2+Zm^2}{(X^2+Y^2+1)^2 }}, \\
W&=& \frac{1}{Z}=W_1-\frac{8}{m^2}W_2, \quad \mbox{where}\quad W_1=u_Z=\frac{1}{Z}+\frac{1}{Z+m^2/4}, 
\quad W_2=1-\frac{1}{2}Zu_Z.\nonumber
\end{eqnarray}
(The sign of $\eta_B$ is fixed by \eqref{monopoleA}; the opposite sign corresponds to $\tau\to-\tau$.)
This is of the form \eqref{newWSFK} with $k_1=0$, so the Burns metric is in an $SL(3, \R)$ orbit of an ASD Ricci-flat metric
corresponding to the monopole $W=W_1$. This Ricci--flat metric is
the Eguchi--Hanson instanton. To see it, first solve the monopole equation \eqref{monopoleA} with
$W=W_1, \eta=\eta_1$ to find $\eta_1=2\eta_B$. In the Burns metric $(d\tau+\eta)=\sigma_3,$
and so $\tau$ is periodic with  period $4\pi$ which gives AE asymptotics. Set $\tau=2\psi$, where $\psi$ is periodic with period $2\pi$.
A coordinate transformation 
$Z=\frac{r^2-m^2}{8}$
puts the metric in the Eguchi--Hanson form
\be
\label{EH}
g_{EH}=\Big(1-\frac{m^4}{r^4}\Big)^{-1} dr^2+\frac{1}{4}r^2(d\theta^2+\sin^2{\theta}d\phi^2)+
\frac{1}{4}r^2 \Big(1-\frac{m^4}{r^4}\Big)(d\psi+\cos{\theta}d\phi)^2.
\ee
We note that this { monopole} transformation replaces the AE asymptotics with ALE: With
$\psi\sim\psi+2\pi$ the metric (\ref{EH}) asymptotically looks like $\R^4/\Z_2$.
\end{example}

\section{The Chen-Teo case}
\label{sec:CT}
%

In this section we shall apply the results of section \ref{sec:CK} to construct the Einstein-Maxwell geometries presented in \cite{AD25}, which are charged versions of the Chen-Teo metric \cite{CT1, CT2} and contain a new AF Einstein-Maxwell gravitational instanton (discussed in \S\ref{sec:instanton} below). 

\subsection{The solution}

We start from the Ricci-flat Chen-Teo metric \cite[Eq. (2.1)]{CT2}: 
\begin{align}\label{CTmetric}
g = \frac{(F d\tau+G d\phi)^2}{(x-y)FH}+\frac{kH}{(x-y)^3}\left(\frac{d{x}^2}{\X} - \frac{d{y}^2}{\Y} - \frac{\X\Y}{kF}d\phi^2\right)
\end{align}
where 
\begin{align}
& \X=a_0+a_1x+a_2x^2+a_3x^3+a_4x^4, \quad
\Y=a_0+a_1y+a_2y^2+a_3y^3+a_4y^4, \quad F =y^2\X-x^2\Y, \nonumber \\
& H = (\nu x+y)[(\nu x-y)(a_1-a_3xy)-2(1-\nu)(a_0-a_4x^2y^2)], \nonumber \\
& G = [\nu^2a_0+2\nu a_3y^3+(2\nu-1)a_4 y^4]\X+[(1-2\nu)a_0-2\nu a_1 x-\nu^2a_4 x^4]\Y \label{metricfunctionsRFCT}
\end{align}
and $a_0,...,a_4,k,\nu$ are constants. See \cite{CT2} for a detailed analysis of the geometry and its various limits. The parameter $\nu$ is restricted by $-1\leq\nu\leq1$. The metric is ALF if $-1<\nu<1$, and ALE if $\nu=\pm1$. If $\nu=-1$, the solution reduces to a triple-collinearly-centred Gibbons-Hawking metric. If $\nu=1$, the solution is isometric to the Ricci-flat Pleba\'nski-Demia\'nski metric.

The geometry \eqref{CTmetric} was shown to be conformally K\"ahler in \cite{Aksteiner:2021fae}. The $SU(\infty)$ Toda formulation was obtained in \cite{Araneda:2023xnv}: assuming $\nu\neq-1$ and setting
\begin{equation}\label{TodaCT}
\begin{aligned}
& \psi = \frac{\sqrt{k} \, \tau}{(\nu+1)}, \quad Z = \frac{\nu x+y}{x-y}, \quad Y = \frac{(\nu+1)\phi}{\sqrt{k}}, \quad dX = -(\nu+1)\left(\frac{xdx}{\X}-\frac{ydy}{\Y} \right), \\
& W = \frac{k}{(\nu+1)^2}\frac{(x-y)H}{F}, \qquad \eta = \frac{\sqrt{k}}{(\nu+1)}\frac{G}{F}d\phi, \qquad e^{u} = \frac{-\X\Y}{(x-y)^4},
\end{aligned}
\end{equation}
the metric \eqref{CTmetric} becomes \eqref{Todametric}, and the (closed) K\"ahler form $\hat\kappa$ is \eqref{KahlerformCK}.

In \cite[Section 5.3]{Araneda:2023xnv}, this formulation was used to construct families of Einstein-Maxwell generalisations of \eqref{CTmetric} from solutions to the modified monopole equation \eqref{modMonopoleW}. A unique solution was however not identified. Here, we shall apply Theorem \ref{thm:CK}, which singles out the specific monopole \eqref{newWCK} and gives the solution presented in \cite{AD25}. 

Since the metric \eqref{CTmetric} is Ricci-flat, we can use the results of section \ref{sec:RFseeds}. Recall that the solution $u$ to the Toda equation remains fixed under $SL(3,\R)$ transformations, so the function $e^{u}$ for the Einstein-Maxwell metric is still given by \eqref{TodaCT}, with the functions $\X$ and $\Y$ given by \eqref{metricfunctionsRFCT}. The transformations change $W\to W'$ and $\eta\to\eta'$, which, in view of \eqref{TodaCT}, gives $H\to H'$ and $G\to G'$ respectively. The procedure is then as follows:
\begin{itemize}
\item Find the new monopole $W'$ using \eqref{newWCKRFseed}; then deduce the new function $H'$.
\item Integrate the equation \eqref{d1formprime1} to find the 1-form $\eta'$; then deduce the new function $G'$.
\end{itemize}

For the first step, from \eqref{newWCKRFseed} we need $Z'=k_1+k_2Z$, $\ell=k_3\sigma+k_4$, and $q= k_1(k_3\sigma+k_4)+k_2k_5$, where $\sigma$ is the constant in \eqref{WRicciFlatCK}. Now, as argued in \S\ref{sec:RFseeds}, $SL(3,\R)$ transformations applied to a Ricci-flat seed only add electromagnetic and NUT charges. Since the metric \eqref{CTmetric} already has non-trivial NUT charge, the only new parameter will be the electromagnetic charge. For simplicity, it is then convenient to make several choices for the constants $k_1,...,k_5$: 
\begin{align}\label{choicesconstants}
k_1=0, \quad k_2=1, \quad k_3=1, \quad k_4=0,
\end{align}
which leaves $k_5=q$ as the only non-trivial parameter. It is also convenient to define $Q:=-q/\sigma$. Using \eqref{TodaCT}, we deduce $\sigma=\frac{2k}{(\nu+1)}$. The new monopole is then
\begin{align}
W' = \frac{2k}{(\nu+1)}\left[ Z \left( 1-\frac{Zu_Z}{2} \right) - Q\frac{Zu_Z}{2}\right].
\end{align}
From here we deduce the new function $H'$ as
\begin{align}
H' ={}& \frac{(\nu+1)^2}{k}\frac{FW'}{(x-y)} \nonumber \\
={}& (\nu x+y)\left[(\nu x-y+Q(x+y))(a_1-a_3xy) - (2(1-\nu)-4Q)(a_0-a_4x^2y^2) \right]. \label{newHCT}
\end{align}

For the second step, recall that $d\eta'$ is given by \eqref{d1formprime1}. Using that $\partial_{Y}$ is Killing, we can write $\eta'=\omega' dY$ for some function $\omega'$, so \eqref{d1formprime1} becomes
\begin{align}
d\omega' = W'_{X}dZ-Z^2\partial_{Z}(Z^{-2}W'e^{u})dX.
\end{align}
Integrating this equation we find $\omega'$. Finally, since $G'$ is given by $\eta' = \frac{\sqrt{k}}{(\nu+1)}\frac{G'}{F}d\phi$, we find
\begin{align}
G' ={}& \frac{(\nu+1)^2}{k}F\omega' \nonumber \\
={}& [\nu^2 a_0+2\nu a_3 y^3 +(2\nu-1)a_4y^4 - Q(\nu a_1 y + (2\nu-1)a_3 y^3 +2(\nu-1)a_4y^4) ] \X \nonumber \\
& + [(1-2\nu)a_0 - 2\nu a_1x - \nu^2a_4x^4 + Q(2(\nu-1)a_0+(2\nu-1)a_1x+\nu a_3 x^3)]\Y. \label{newGCT}
\end{align}

The Einstein-Maxwell metric is then 
\begin{align}\label{EMCTmetric}
g' = \frac{(F d\tau+G' d\phi)^2}{(x-y)FH'}+\frac{kH'}{(x-y)^3}\left(\frac{d{x}^2}{\X} - \frac{d{y}^2}{\Y} - \frac{\X\Y}{kF}d\phi^2\right)
\end{align}
where $\X,\Y$ are the same as in \eqref{metricfunctionsRFCT}, and the functions $H'$ and $G'$ are given by \eqref{newHCT} and \eqref{newGCT}. This is the metric presented in \cite[Eq. (1)]{AD25}. The Maxwell field is given by \eqref{MaxwellFieldsCK}, \eqref{KahlerformCK} and \eqref{ricciformCK}, which leads to \cite[Eq. (2)]{AD25}.

\section{Three-centred AF and ALF Einstein--Maxwell instantons}
\label{sec:instanton}

\subsection{Multi-centre structures}
\label{sec:3centres}
Tod showed that the study of toric Hermitian Ricci-flat metrics reduces to the axisymmetric Laplace equation in $\R^3$ \cite{Tod:2020ual}. Based on this reduction, Biquard and Gauduchon were able to classify all toric, Hermitian (non-K\"ahler), ALF, Ricci-flat instantons \cite{BG1}, and an analogous classification for ALE was obtained in \cite{AL25}. The classifications show that the metrics can be written in terms of a key generating function: an axisymmetric harmonic function in $\R^3$ that exhibits a `multi-centre' structure. Here we show that a similar structure exists for the solution \eqref{EMCTmetric}.

\begin{prop}
Consider Euclidean 3-space $\R^3$ with cylindrical coordinates $(\rho, z,\phi)$. The Einstein-Maxwell metric \eqref{EMCTmetric} is entirely generated by the following axisymmetric harmonic function:
\begin{align}\label{VEMCT}
V = c_0 \log\rho^2+\sum_{i=1}^{3}c_{i}\left[ 2d_i-(z-z_i)\log\left( \frac{d_i+(z-z_i)}{d_i -(z-z_i)}\right) \right],
\end{align}
where $d_i=\sqrt{\rho^2+(z-z_i)^2}$, the parameters $c_0, c_i, z_i$ are
\begin{equation}\label{parameters3centres}
\begin{aligned}
& c_0 = \frac{\nu-1}{2}, \quad 
z_1 = \frac{a_ 4(r_ 1r_ 2+r_ 3r_ 4)}{2}, \quad 
z_2 = \frac{a_ 4(r_ 1r_ 3+r_ 2r_ 4)}{2}, \quad 
z_3 = \frac{a_ 4(r_ 2r_ 3+r_ 1r_ 4)}{2}, \\
& c_1 = \frac{-(r_ 1r_ 2-r_ 3r_ 4)(1+\nu)}{a_ 4r_{13}r_{23}r_{14}r_{24}}, \qquad
c_2 = \frac{-(r_ 1r_ 3-r_ 2r_ 4)(1+\nu)}{a_ 4r_{12}r_{23}r_{14}r_{34}}, \qquad
c_3 = \frac{(r_ 1r_ 4-r_ 2r_ 3)(1+\nu)}{a_ 4r_{12}r_{13}r_{24}r_{34}},
\end{aligned}
\end{equation}
$r_1,...,r_4$ are the roots of the polynomial $\X$, and $r_{ij}:=r_{i}-r_{j}$.
\end{prop}

\begin{proof}
We first note that, when an extra symmetry $\partial_{Y}$ is present, the Ward transformation maps the Toda equation \eqref{TodaEquation} to the axisymmetric Laplace equation in $\mathbb{R}^3$. The transformation is as follows. Define a new coordinate $\rho$ by $\rho^2=e^u$ and its harmonic conjugate $z$ by $z_{Z}=-\rho^{-1}\rho_X$, $z_{X}=\rho\rho_{Z}$. Introducing a function $V$ by 
\begin{align}\label{defV}
Z = \frac{\rho V_{\rho}}{2}, \qquad X = -\frac{V_{z}}{2},
\end{align}
a calculation shows that $V$ solves the axisymmetric Laplace equation $V_{zz} + \rho^{-1}(\rho V_{\rho})_{\rho} = 0$. We now consider the class of monopoles \eqref{newWCKRFseed}, and for simplicity we henceforth omit the primes. Using the transformation \eqref{defV}, a calculation shows that the whole geometry can be expressed in terms of $V$: 
\begin{align}\label{EMtoric}
g ={}& \frac{1}{W}(d\psi+\omega d Y)^2+W\rho^2 d Y^2+e^{2\mu}( d\rho^2+dz^2), 
\end{align}
where
\begin{equation}\label{EMmetricfunctions}
\begin{aligned}
W ={}& \ell\frac{\rho V_{\rho}}{2}\left(1+\frac{V_{\rho} V_{zz}}{\rho(V_{zz}^2+V_{\rho z}^2)} \right) - q\frac{V_{\rho} V_{zz}}{\rho(V_{zz}^2+V_{\rho z}^2)}, \\
\omega ={}& \ell\frac{\rho}{2}\left( \frac{V_{\rho}^2 V_{\rho z}}{V_{zz}^2+V_{\rho z}^2} - \rho V_{z}  \right) + \ell U + q\left( z - \frac{V_{\rho} V_{\rho z}}{V_{zz}^2+V_{\rho z}^2}  \right), \\
e^{2\mu} ={}& \frac{W\rho^2}{4}(V_{zz}^2+V_{\rho z}^2),
\end{aligned}
\end{equation}
and $U$ is the harmonic conjugate of $V$, defined by $U_{z}=-\rho V_{\rho}$, $U_{\rho}=\rho V_{z}$.

The formulae \eqref{EMtoric}-\eqref{EMmetricfunctions} are general. For the metric \eqref{EMCTmetric}, the coordinates $(\rho, z)$ were given in \cite{AD25}: 
(note that this $z$ has the opposite sign to the one in \cite{AD25})
\begin{align}
\rho = \frac{\sqrt{-\X(x)\Y(y)}}{(x-y)^2}, \qquad 
 z = -\frac{[2a_0+2xy(a_2+a_4 xy)+(x+y)(a_1+a_3 xy)]}{2(x-y)^2}.
\end{align}
Using $Z = (\nu x+y)/(x-y)$ and these expressions, one can check that the following is true:
\begin{align}\label{4pole}
Z = c_0 + c_1\sqrt{\rho^2+( z- z_1)^2}+c_2\sqrt{\rho^2+( z- z_2)^2}+c_3\sqrt{\rho^2+( z- z_3)^2}, 
\end{align}
where $c_0, c_i,  z_i$ are given in \eqref{parameters3centres}. With the above expressions we can then find $V$ by integrating \eqref{defV}: the result is \eqref{VEMCT}.
\end{proof}

\subsection{Regularity}
\label{sec:regularity}
To prove that the 6-parameter family of solutions \eqref{EMCTmetric} contains a regular Einstein-Maxwell instanton, we need to show that, for some choice of the parameters and range of the coordinates, there are no conical, orbifold, or curvature singularities. As in \cite{AD25}, we shall work in the following ranges:
\begin{align}\label{region}
-\infty<r_1<y < r_2<x<r_3<0<r_4, \qquad
-1<\nu<1-2Q.
\end{align}

\subsubsection{Rod structures}
\label{sec:rodstructures}
Since the solution \eqref{EMCTmetric} has an isometric action of the 2-torus $T^2=S^1\times S^1$, the regularity analysis can be conveniently done using the rod structure formalism \cite{CT0}, which allows one to deal systematically with the degeneration of the $T^2$-action, and encodes invariant topological information. 

The Weyl-Papapetrou coordinates $(\rho,z)$ introduced in \S\ref{sec:3centres}  are especially useful in this context. The $T^2$-action degenerates at the `axis' $\{\rho=0\}$. This axis is divided into a number of intervals $R_i=(z_{i-1},z_{i})$, $i=1,\dots,4$, with $z_0=-\infty$, $z_4=+\infty$, called rods, characterised by having an $S^1$-stabiliser. The extremes of the rods are isolated points $z_i$ which have $T^2$-stabiliser, and are called nodes or turning points. Each rod $R_i$ has an associated rod vector $l_i$: a Killing vector that vanishes on $R_i$, normalised so that 
\begin{align}\label{normalisation}
\lim_{\rho\to0, \, z\in R_i} \frac{|d(|l_i|^2)|^2}{4|l_i|^2} = 1.
\end{align}
Provided $l_i$ has closed orbits, this ensures that they are $2\pi$-periodic. The regularity conditions then reduce to analysing whether the rod vectors are related by 
\begin{align}\label{regularity0}
l_{i-1}+\varepsilon_{i}l_{i+1} = p_{i}l_{i},
\end{align}
for all $i$, where $\varepsilon_{i}=\pm1$ and $p_{i}\in\mathbb{Z}$. 

The regularity analysis will be most conveniently done in terms of the function
\begin{align}\label{piecewiselinearf}
f(z) := Z(\rho,z)\big|_{\rho=0} = c_0 + c_{1}|z-z_1|+c_{2}|z-z_2|+c_{3}|z-z_3|,
\end{align}
where in the second equality we used \eqref{4pole}. We note that the conditions \eqref{region}, together with the expression $Z=\frac{(\nu x+y)}{(x-y)}$, give $Z<0$, which implies $f<0$ (thus our analysis will involve opposite signs when compared to \cite{BG1, AL25}, where the convention is $f>0$). 
Using \eqref{EMtoric} and \eqref{EMmetricfunctions}, the rod vectors satisfying \eqref{normalisation} can be computed to be
\begin{align}\label{rodvectors}
 l_{i} = f'_{i}(-\omega_i\partial_{\psi}+\partial_{Y}),
\end{align}
where $f'_{i}=f'|_{R_{i}}$ and $\omega_{i}=\omega|_{R_{i}}$. The regularity conditions are then
\begin{subequations}
\begin{align}
f'_{i-1}+\varepsilon_{i}f'_{i+1} ={}& p_{i}f'_{i}, \label{reg1} \\
f'_{i-1}\omega_{i-1}+\varepsilon_{i}f'_{i+1}\omega_{i+1} ={}& p_{i}f'_{i}\omega_{i}. \label{reg2}
\end{align}
\end{subequations}
A computation gives
\begin{align}
\omega_{i}-\omega_{i-1} = \sigma f_{i-1}(f_{i-1}+Q)\left(\frac{1}{f'_{i}} - \frac{1}{f'_{i-1}} \right). \label{diffomegas}
\end{align}
Replacing the expression for $p_{i}f'_{i}$ obtained from \eqref{reg1} into equation \eqref{reg2}, and using also \eqref{diffomegas}, after some computations we get
\begin{align}\label{reg3}
f_{i} = \varepsilon_{i}f_{i-1}\left( \frac{ f_{i-1} +Q}{ f_{i}+Q} \right) \left( \frac{f'_{i}-f'_{i-1}}{f'_{i+1}-f'_{i}} \right).
\end{align}
The regularity conditions are now equivalent to \eqref{reg1} and \eqref{reg3}.

\subsubsection{Conical and orbifold singularities}
Using \eqref{piecewiselinearf}, we have
\begin{align}\label{slopes0}
f'_1 = -c_1-c_2-c_3, \qquad
f'_2 = c_1-c_2-c_3, \qquad
f'_3 = c_1+c_2-c_3, \qquad
f'_4 =-f'_1.
\end{align}
This can be expressed explicitly in terms of the roots $r_1,...,r_4$ using \eqref{parameters3centres}.
For simplicity, since $a_4$ is free, we can choose it so that $f'_1=1$. This gives:
\begin{align}\label{slopesCT}
f'_1 = 1 ,\qquad
f'_2 = \frac{r_1 r_{32} r_{42}}{r_2 r_{31} r_{41}}, \qquad
f'_3 = -\frac{r_3 r_{21} r_{42}}{r_2 r_{31} r_{43}}, \qquad
f'_4 = -1.
\end{align}
The choice \eqref{region} for the roots then implies
\begin{align}\label{orderslopes}
1 = f'_1 > f'_2 > 0 > f'_3 > f'_4 = -1.
\end{align}

\begin{prop}
In the region \eqref{region}, the conical and orbifold singularities of the 6-parameter family of ALF geometries \eqref{EMCTmetric} can only be removed with $\varepsilon_2=\varepsilon_3=1$ and $p_2=p_3=1$ in \eqref{regularity0}. The resulting regular Einstein--Maxwell instantons are AF.
\end{prop}

\begin{proof}
We need to solve \eqref{reg1} and \eqref{reg3} for $i=2,3$. As in \cite{BG1}, it is convenient to set $s := f'_2 $,  $t := - f'_3$, so, using \eqref{orderslopes}, we have $0 < s < 1$ and $0 < t < 1$. The regularity conditions become
\begin{equation}\label{regCT}
\begin{aligned}
&1-\varepsilon_{2}t = p_{2}s, \quad s-\varepsilon_{3} = -p_{3}t, \\
& \frac{f_{2}}{f_{1}} = \varepsilon_{2}\left( \frac{ f_{1} + Q }{ f_{2} + Q} \right) \left( \frac{1-s}{t+s} \right), \qquad
\frac{f_{3}}{f_{2}} = \varepsilon_{3}\left( \frac{ f_{2} + Q }{ f_{3} + Q} \right) \left( \frac{t+s}{1-t} \right). 
\end{aligned}
\end{equation}
Defining $f_{i}:=f(z_{i})$ and $z_{ij}:=z_{i}-z_{j}$, from \eqref{piecewiselinearf} we have 
\begin{equation}
\begin{aligned}
f_{1} + Q ={}&  (c_0+Q) - \tfrac12[(t+s)z_{21} + (1-t)z_{31}], \\
f_{2} + Q ={}&  (c_0+Q) - \tfrac12[(1-s)z_{21} + (1-t)z_{32}], \\
f_{3} + Q ={}&  (c_0+Q) - \tfrac12[(1-s)z_{31} + (t+s)z_{32}].
\end{aligned}
\end{equation}
Using \eqref{parameters3centres} and \eqref{region}, we deduce 
\begin{align}\label{idcoeff}
c_0+Q = \frac{1}{2}(\nu-1+2Q)<0,
\end{align}
and since $0 < s < 1$ and $0 < t < 1$, we then get $f_{i}+Q<0$ for all $i$.
Using then \eqref{regCT}, we deduce that $\varepsilon_{2}>0$ and $\varepsilon_{3}>0$, therefore $\varepsilon_{2} = +1$ and $\varepsilon_{3} = +1$.
The regularity conditions \eqref{regCT} can then be written as
\begin{align}\label{regCT2}
1-t = p_2 s, \qquad 1-s=p_3 t, \qquad \frac{1-s}{t+s} = \frac{f_2}{f_1}\frac{(f_2+Q)}{(f_1+Q)}, \qquad \frac{1-t}{t+s} = \frac{f_2}{f_3}\frac{(f_2+Q)}{(f_3+Q)}.
\end{align}
Using again $0 < s < 1$ and $0 < t < 1$, from the first two equations we deduce $p_2>0$, $p_3>0$. Furthermore, we have $f_1<f_2<0$ and $f_3<f_2<0$, so $|f_1|>|f_2|$ and $|f_3|>|f_2|$. Using that $f_i+Q<0$, we get $f_1+Q<f_2+Q<0$ and $f_3+Q<f_2+Q<0$, so $|f_1+Q|>|f_2+Q|$ and $|f_3+Q|>|f_2+Q|$. This implies that 
\begin{equation}
\begin{aligned}
 \frac{1-s}{t+s} ={}& \frac{f_2}{f_1}\frac{(f_2+Q)}{(f_1+Q)} 
 = \frac{|f_2|}{|f_1|}\frac{|f_2+Q|}{|f_1+Q|}<1, \\
\frac{1-t}{t+s} ={}& \frac{f_2}{f_3}\frac{(f_2+Q)}{(f_3+Q)} 
 = \frac{|f_2|}{|f_3|}\frac{|f_2+Q|}{|f_3+Q|}<1,
\end{aligned}
\end{equation}
which leads to $1-s<t+s$ and $1-t<t+s$, and therefore $1-t<2s$ and $1-s<2t$. Using the first two equations in \eqref{regCT2}, we then deduce 
\begin{align}
 0<p_2<2, \qquad 0<p_3<2
\end{align}
which implies that $p_2=p_3=1$. So the only solution to the regularity conditions \eqref{regularity0} is $l_1+l_3=l_2$, $l_2+l_4=l_3$. Thus $l_4=-l_1$, so the solution is AF. (In \cite{AD25} the rod vectors $l_3, l_4$ are oriented oppositely, so this reads $l_4=l_1=l_2+l_3$.) The remaining two equations in \eqref{regCT2} then cut the 6-parameter family down to the 3-parameter family of \cite{AD25}; the existence of solutions in the region \eqref{region} is shown there.
\end{proof}

\subsubsection{Curvature singularities}
Given the form \eqref{EMtoric} of the metric, if we can show that $W>0$ whenever \eqref{region} holds, then there will be no curvature singularities in our region of interest.
\begin{prop}
The function $W$ for the solution \eqref{EMCTmetric} is strictly positive in the region \eqref{region}.
\end{prop}

\begin{proof}
We consider $W$ as given in \eqref{EMmetricfunctions}. The parameters $\ell,q$ were introduced in \eqref{parameterQ}. For our solution \eqref{EMCTmetric}, the choice \eqref{choicesconstants} implies $\ell=\sigma$, and we also have $q=-\sigma Q$. We can then write 
\begin{align}\label{WB}
W = \sigma Z \frac{4B}{\rho^2(V_{ z z}^2+V_{\rho z}^2)}
\end{align}
where we defined
\begin{align}
B = \frac{1}{4} \left[ \rho^2(V_{ z z}^2+V_{\rho z}^2)+\rho V_{\rho}V_{ z z}+2QV_{ z z} \right].
\end{align}
We first note the identities
\begin{align}\label{derivativesV}
V_{ z z} = -2\sum_{i}\frac{c_i}{d_i}, \qquad
V_{\rho z} = \frac{2}{\rho}\sum_{i}\frac{c_i( z- z_i)}{d_i}, \qquad
V_{\rho} = \frac{2}{\rho}\left[c_0+\sum_{i}c_{i}d_{i} \right].
\end{align}
This leads to $\rho^2(V_{ z z}^2+V_{\rho z}^2)>0$, except perhaps when $\rho=0$. At $\rho=0$, we find
\begin{align}
\rho^2(V_{ z z}^2+V_{\rho z}^2) \big|_{\rho=0} = 4 f'^{2}.
\end{align}
In view of \eqref{orderslopes}, we have $f'\neq0$ everywhere, so $\rho^2(V_{ z z}^2+V_{\rho z}^2)>0$. Thus, recalling $Z<0$ and $\sigma=\frac{2k}{(\nu+1)}>0$, positivity of $W$ is equivalent to showing $B<0$. To show this, we note
\begin{align}\label{expressionB}
B = \left(\sum_{i}\frac{c_i\rho}{d_i} \right)^2+\left(\sum_{i}\frac{c_{i}( z- z_i)}{d_{i}}\right)^2 -  \left(\sum_{i}c_id_i \right)\left(\sum_{j}\frac{c_j}{d_j} \right) - (c_0+Q)\left(\sum_{i}\frac{c_i}{d_i} \right).
\end{align}
We have $c_{i}<0$ (since $f'_i-f'_{i+1}=-2c_i>0$ by \eqref{orderslopes}), $\sum_{i}c_{i}=-1$, and $c_0+Q<0$. Thus the first two terms in \eqref{expressionB} are $\leq1$ and the third term is $\leq-1$ (cf. the identities in \cite[Section 2.1]{BG2}), and the last term is $<0$. Hence $B<0$, which gives $W>0$.
\end{proof}

\subsection{ALF instantons outside the region \texorpdfstring{\eqref{region}}{(6.8)}}
\label{sec:ALFoutside}
Proposition 6.2 uses \eqref{region} in an essential way, through $1>f'_2>0>f'_3>-1$ and $f_i+Q<0$. Outside \eqref{region} the family \eqref{EMtoric}--\eqref{EMmetricfunctions} contains regular instantons which are ALF but not AF. Suppose $\ell<0$, $c_i<0$ and $f_i<0$, and put $a_i=-c_i$. The identity \eqref{expressionB} can then be rewritten as
\[
B=(c_0+Q)\sum_j\frac{a_j}{d_j}-\sum_{i<j}\frac{a_ia_j(z_i-z_j)^2}{d_id_j}\;\geq\;\sum_i\frac{a_i(f_i+Q)}{d_i},
\]
where $Q=-q/\ell$. Hence $g$ is positive definite if $f_i+Q>0$ for $i=1,2,3$, and it is not if $f_i+Q<0$ for some $i$, because then $B<0$ near $z_i$. Writing $\mathcal{G}(x)=x(x+Q)$, the conditions \eqref{regularity0} reduce to two linear equations for the slopes $f'_i$ and to
\[
\mathcal{G}(f_i)=\varepsilon_i\,\frac{f'_i-f'_{i-1}}{f'_{i+1}-f'_i}\,\mathcal{G}(f_{i-1}),\qquad i=2,3.
\]
Let $p\geq1$ and $2\leq m\leq p+1$ be integers, and take $\varepsilon_2=\varepsilon_3=1$, $(p_2,p_3)=(-p,m)$. Using the scalings of the family to set $f'_1=1$ and $f_1=-1$, we find
\[
f'=\Big(1,\tfrac{1-m}{1+pm},-\tfrac{p+1}{1+pm},-1\Big),\qquad f_1=-1,\qquad f_2=\tfrac12\Big(-Q\pm\sqrt{Q^2-4r(Q-1)}\Big),
\]
with $r=\frac{m(p+1)}{p+2-m}$, and $f_3=-\tfrac12\big(Q+\sqrt{Q^2+4r_3\mathcal{G}(f_2)}\big)$ with $r_3=\frac{p+2-m}{p(m-1)}$. For every $Q>2r+2\sqrt{r(r-1)}$ this solves all the conditions (for $m=2$ only the upper sign does). The resulting metrics have the following properties:
\begin{itemize}
\item they are complete ALF Einstein--Maxwell instantons, with $W\to-\ell(c_0+Q)>0$ at infinity;
\item they are defined on a four--manifold obtained by plumbing two disc bundles over $S^2$ of degrees $-p$ and $m$, and the circle bundle at infinity has degree $pm+1$;
\item if $(p,m)=(2,2)$ then the mass is negative. This is allowed because $4F^+\circ F^-$ satisfies no energy condition; scalar-flat Einstein--Maxwell ALF instantons with negative mass were found in \cite{AKK}. We conjecture that the mass is negative for all other values of $(p,m)$.
\end{itemize}
For example, $(p,m)=(2,2)$ and $Q=11$ give $f_i=(-1,-5,-6)$, $z_2-z_1=20$, $z_3-z_2=\tfrac53$ and $c_0=\tfrac{22}3$. Hence there are infinitely many one-parameter families of toric, Hermitian Einstein--Maxwell ALF instantons with three nodes. For $Q=0$ the condition $f_i+Q>0$ cannot hold, consistently with \cite{BG1}. Details will be given in \cite{ADL}.


\section{Harmonic maps II. The Yang equation in toric EM geometry}
\label{sec:harmonic2}

In \cite{Woodh} Nick Woodhouse (see also \cite{MW}) proposed a generalisation of the Yang equation approach  to toric Einstein--Maxwell space--times. A modification of the Woodhouse ansatz to the Riemannian setting is as follows:
There exist local coordinates $(r, z, \phi^1, \phi^2)$ such that a toric Riemannian Einstein--Maxwell 
structure $(g, F=dA )$ takes the form
\be
\label{canonicaltoric}
g=\Omega^2(dr^2+dz^2)+G_{ij}d\phi^i d\phi^j,
\ee
where $\Omega,  G_{ij}$ depend on $(r, z)$. 
Let $A^+, A^-$ be one--forms such that  $F^{\pm}=dA^{\pm}$ (compare \S\ref{selfduality})
and
\[
A^{\pm}= {A^{\pm}}_1d\phi^1+ {A^{\pm}}_2 d\phi^2.
\]
Then the following matrix $\mathcal{J}=\mathcal{J}(r, z)$
\be
\label{NickEM}
\mathcal{J} =\begin{pmatrix}
 -G_{11}-8{A^-}_1{A^+}_1  &-G_{12}-8{A^-}_1 {A^+}_2 &2\sqrt{2}i {A^-}_1  \\
 -G_{12} -8{A^-}_2{A^+}_1 & 
 -G_{22}-8{A^-}_2{A^+}_2  &
2\sqrt{2}i  {A^-}_2 \\
 2\sqrt{2}i  {A^+}_1 &2\sqrt{2}i{A^+}_2 & 1
\end{pmatrix}.
\ee
satisfies $\det{(\mathcal{J})}=r^2$, and the Yang equation
\be
\label{JEQ}
r^{-1}\p_r(r\mathcal{J}^{-1}\p_r \mathcal{J})+\p_z(\mathcal{J}^{-1}\p_z \mathcal{J})=0,
\ee
 together with additional conditions ensuring that the two forms $dA^{\pm}$ are SD/ASD. In Lorentzian signature these conditions were worked out explicitly by Woodhouse \cite{Woodh}.
We shall give two examples of this construction: the analytic continuation of  Lorentzian Einstein--Maxwell multi--black hole space--times, and the scalar--flat K\"ahler Burns metric.
\subsection{Majumdar--Papapetrou Instantons}
These solutions arise as analytic continuations of multi--centered Einstein--Maxwell black holes, and depend on
a harmonic function on $\R^3$, which we assume to be axisymmetric to stay within the toric framework.
They belong to the IWP class we discussed in Example \ref{ex:IWP}.
In what follows we shall only consider the toric MP metrics 
\be
\label{MPmetric}
g=U^2(dr^2+r^2d\phi^2+dz^2)+U^{-2}d\tau^2
\ee
where $U=U(r, z)$ is an axisymmetric harmonic function on $\R^3$, i.e.
\be
\label{axiU}
U_{rr}+\frac{1}{r}U_r+U_{zz}=0.
\ee
With any solution to (\ref{axiU}) we can associate the Stokes stream function $S(r, z)$ which satisfies
\be
\label{Stream}
S_z=r U_r, \quad S_r=-r U_z.
\ee
The integrability condition for the existence of $S$ is (\ref{axiU}) and conversely, the integrability condition for the existence of $U$ is a condition\footnote{Both $U$ and $S$ can be used to construct eigenfunctions of the hyperbolic Laplacian for the metric $h_0=r^{-2}(dr^2+dz^2)$. Setting $u=\sqrt{r}U, w=\sqrt{r}^{-1}S$ we get hyperbolic Helmholtz equations with different eigenvalues
\[
\Delta_0 u=-\frac{1}{4}u, \quad \Delta_0 w=\frac{3}{4}w.
\]
}
\be
 S_{rr}-\frac{1}{r}S_r+S_{zz}=0
\ee
which differs by sign from (\ref{axiU}).
The Maxwell potential $A=A^++A^-$ can be found in terms of $U, S$:
\be
\label{AMP}
A^{\pm}=\frac{1}{2}(Sd\phi\pm U^{-1} d\tau),\quad\mbox{so that}\quad F=dS\wedge d\phi.
\ee
We can now read off the solution 
(\ref{NickEM}) of the $\mathcal{J}$--equation (with $(\phi^1,\phi^2)=(\tau,\phi)$)
\be
\label{MPJ}
\mathcal{J}(r, z)=
\begin{pmatrix}
 U^{-2} & 2U^{-1}S  & -\sqrt{2}i U^{-1}   \\
-2U^{-1}S & -r^2U^2-2S^2 & \sqrt{2}iS \\
 \sqrt{2}iU^{-1} &  \sqrt{2}iS &1  
\end{pmatrix}.
\ee
The original $(r, z)$ coordinates are, in this case, also the Weyl--Papapetrou coordinates.
\subsubsection{Example: Extreme Reissner--Nordstr\"om instanton}
Restricting to one centre and placing it at $z=0$ gives the 
Riemannian extreme  Reissner–Nordstr\"om (RN) instanton
(Example \ref{sec:RN}, see also \cite{HR})
with
\[
U=1+\frac{m}{\sqrt{r^2+z^2}} ,
\quad S=-\frac{mz}{\sqrt{r^2+z^2}}.
\]
The general Majumdar--Papapetrou $\mathcal{J}$--matrix (\ref{MPJ}) reduces to
\be
\label{RNJ}
\mathcal{J}=\begin{pmatrix}
  \frac{r^2+z^2}{(\sqrt{r^2+z^2}+m)^2}  
  &-\frac{2mz}{\sqrt{r^2+z^2}+m}
 &
 \frac{-i\sqrt{2}\sqrt{r^2+z^2}}{\sqrt{r^2+z^2}+m} \\
  \frac{2mz}{\sqrt{r^2+z^2}+m}  & 
 \frac{-r^2(\sqrt{r^2+z^2}+m)^2-2m^2z^2}
 {r^2+z^2}&
  \frac{-i\sqrt{2}mz}{\sqrt{r^2+z^2}} \\
\frac{i\sqrt{2}\sqrt{r^2+z^2}}{\sqrt{r^2+z^2}+m }  & \frac{-i\sqrt{2}mz}{\sqrt{r^2+z^2}} & 1
\end{pmatrix}
\ee
with boundary data on the axis whose analytic continuation from the rod $z>0$ (where, e.g., $\mathcal{J}_{11}=z^2/(z+m)^2$) has a double pole at $z=-m$. This distinguishes
the EM instantons from the Ricci--flat ones where only single poles are allowed.

\subsection{Lift to vacuum Kaluza--Klein black holes}
There exists an analytic continuation of (\ref{RNJ}) which also satisfies (\ref{JEQ}), but is symmetric:
\be
\label{RNJs}
\mathcal{J}_{sym}=\begin{pmatrix}
  -\frac{r^2+z^2}{(\sqrt{r^2+z^2}+m)^2}  
  &\frac{-2imz}{\sqrt{r^2+z^2}+m}
 &
 \frac{i\sqrt{2}\sqrt{r^2+z^2}}{\sqrt{r^2+z^2}+m} \\
  \frac{-2imz}{\sqrt{r^2+z^2}+m}  & 
 \frac{r^2(\sqrt{r^2+z^2}+m)^2+2m^2z^2}
 {r^2+z^2}&
  \frac{-\sqrt{2}mz}{\sqrt{r^2+z^2}} \\
\frac{i\sqrt{2}\sqrt{r^2+z^2}}{\sqrt{r^2+z^2}+m }  & \frac{-\sqrt{2}mz}{\sqrt{r^2+z^2}} & 1
\end{pmatrix}.
\ee
We can  regard (\ref{RNJs}) as a $\mathcal{J}$--matrix corresponding to a complex 
Ricci--flat metric in five dimensions, with a $T^3$ action. An analytic continuation back
to a Lorentzian extreme RN with $\tau=i t$ gives a real  Lorentzian metric in $4+1$ dimensions with
coordinates $(R, t, \theta, \phi, \chi)$ 
\begin{eqnarray}
\label{lift5}
g_{4, 1}&=&V^2(dR^2+R^2(d\theta^2+
\sin^2{\theta} d\phi^2))-V^{-2}dt^2
+\frac{1}{2}(d\chi+ \alpha_\phi d\phi+ \alpha_t dt)^2, \quad \mbox{where}\\
V&=&1+\frac{m}{R}, \quad \alpha_\phi=-2m\cos{\theta},\quad
\alpha_t=2/V.\nonumber
\end{eqnarray}
It has been pointed out to us  by James Lucietti
that (\ref{lift5}) is a special case of the 5D vacuum Kaluza-Klein black hole \cite{Rasheed, Larsen}
in the extremal limit  $J=0, |Q|=|P|$.
The Kaluza--Klein reduction of (\ref{lift5}) 
along the $\chi$ fibre yields a  dyonic extremal RN with equal electric and magnetic charges and 
$|F|^2=0$. Therefore the dilaton is constant, and
the reduction is pure Einstein--Maxwell.
Any Lorentzian EM solution $(g, F=dA)$ with $|F|^2=0$ uplifts to a vacuum 5D solution of the form $(d\chi+2A)^2+ g$ (with the normalisation \eqref{EMeqs}; in \eqref{lift5}, $A=\alpha/(2\sqrt{2})$).
\subsection{The Burns metric}
The Burns metric \eqref{burns} has $U(2)$  as its isometry group, with the right--invariant  $U(1)$ action commuting with the left--invariant $SU(2)$ action. Therefore it is toric for any choice of a left--action of $U(1)$ in $SU(2)$. Setting
\[
\sigma_1+i\sigma_2=e^{-i\tau}(d\theta+i\sin{\theta}d\phi), \quad \sigma_3=d\tau+\cos{\theta}d\phi
\]
the isometric action of $T^2$ is generated by 
$K_1=\p_\tau, K_2=\p_\phi$. 
The Yang matrix
(\ref{NickEM}) with the potentials \eqref{burnspot} is 
\be
\label{Jburns1}
\mathcal{J}=-\frac{1}{4}\begin{pmatrix}
 R^2+m^2 &(R^2+m^2)\cos{\theta} &
 -\frac{\sqrt{2}\,i\,m^2}{R^2+m^2}   \\
(R^2+m^2)\cos{\theta}  &R^2+m^2 &  -\frac{\sqrt{2}\,i\,m^2}{R^2+m^2}\cos{\theta} \\
  -2\sqrt{2}\,i(R^2+m^2)  &  
  -2\sqrt{2}\,i(R^2+m^2)\cos{\theta} &-4  
  \end{pmatrix}.
 \ee  
 Computing the square root of $\det{(\mathcal{J})}$ and taking its harmonic conjugate on the orbit space we find
 \be
 \label{zr}
 r=\frac{R\sqrt{R^2+m^2}\sin{\theta}}{4}, \quad
 z=-\frac{(2R^2+m^2)\cos{\theta}}{8},
 \ee
The expressions for $(r, z)$ can be inverted to find a rather complicated expression for $\mathcal{J}=\mathcal{J}(r, z)$ which 
satisfies the Yang equation (\ref{JEQ}). Evaluating
this solution on the bolt $R=0$, which is the finite rod $|z|<m^2/8$ of the $r=0$ axis, gives
\[
\mathcal{J}(r=0, z)=
\begin{pmatrix}
 -\frac{1}{4}m^2 &2z & \frac{\sqrt{2}\,i}{4}   \\
2z & -\frac{1}{4}m^2 & -\frac{2\sqrt{2}\,i}{m^2}z \\
  \frac{\sqrt{2}\,i}{2}m^2 &  -4\sqrt{2}\,i\,z &1  
\end{pmatrix}, \qquad |z|<\frac{m^2}{8}.
\]
On the semi--infinite rods $\theta=0,\pi$ the boundary values are different; e.g. $\mathcal{J}_{11}=\pm z-\frac{m^2}{8}$ there.

\section{Outlook}
\label{sec:outlook}
We have used the harmonic map formulation of the Riemannian Einstein--Maxwell equations, together with its links to classical projective geometry, to construct (Theorem \ref{theo2}) Einstein--Maxwell instantons from Ricci--flat metrics. An example of this construction is the family of new Einstein--Maxwell instantons arising from the Ricci--flat Chen--Teo orbifolds \cite{AD25}.

In the toric case the resulting harmonic map equations are completely integrable, or even linearisable if an additional assumption of Hermiticity is made. It is an outstanding open problem to find a similar {\em charging} transformation for Riemannian toric Einstein--Maxwell metrics in the presence of a cosmological constant \cite{DGST}, where the integrability is lost as the harmonic map equation acquires a potential term \cite{LPPT, KNR} (see also \cite{Astorino}).

\end{document}